\documentclass[11pt,a4paper,reqno]{amsart}
\usepackage[T1]{fontenc}
\usepackage{lmodern,microtype,mathtools,amssymb,amsthm,booktabs}
\usepackage[hmargin=26mm,vmargin=1in]{geometry}
\usepackage{xcolor}
\definecolor{linkblue}{RGB}{0,0,255}
\usepackage[colorlinks=true,allcolors=linkblue]{hyperref}
\hypersetup{
  pdftitle={Stein ball quotients and the Dey--Kapovich conjecture},
  pdfsubject={Complex Hyperbolic Kleinian Groups, Pluripotential Theory, and Stein Quotients},
  pdfkeywords={Complex hyperbolic Kleinian groups, Dey--Kapovich conjecture, Stein manifolds, Poletsky--Rosay disc envelopes, critical exponent, hyperconvexity, Bergman completeness},
  pdfauthor={Xuanbo Gao}
}

\newtheorem{mainthm}{Theorem}

\newtheorem{theorem}{Theorem}[section]
\newtheorem{lemma}[theorem]{Lemma}
\newtheorem{proposition}[theorem]{Proposition}
\newtheorem{corollary}[theorem]{Corollary}

\theoremstyle{definition}

\newtheorem{example}[theorem]{Example}

\theoremstyle{remark}
\newtheorem{remark}[theorem]{Remark}

\numberwithin{equation}{section}

\makeatletter
\def\l@subsection{\@tocline{2}{0pt}{2.2pc}{5pc}{}}
\makeatother

\newcommand{\B}{\mathbb{B}}
\newcommand{\D}{\mathbb{D}}
\newcommand{\T}{\mathbb{T}}
\newcommand{\C}{\mathbb{C}}
\newcommand{\R}{\mathbb{R}}
\newcommand{\Z}{\mathbb{Z}}
\newcommand{\HC}{\mathbb{H}_{\mathbb{C}}}
\newcommand{\HR}{\mathbb{H}_{\mathbb{R}}}
\newcommand{\inj}{\operatorname{inj}}
\newcommand{\PSH}{\mathrm{PSH}}
\newcommand{\Aut}{\operatorname{Aut}}
\newcommand{\supp}{\operatorname{supp}}
\newcommand{\Rea}{\operatorname{Re}}

\title{Stein ball quotients and the Dey--Kapovich conjecture}

\author{Xuanbo Gao}
\address{Center for Mathematics and Interdisciplinary Sciences, Fudan University and Shanghai Institute for Mathematics and Interdisciplinary Sciences (SIMIS), Shanghai, China }
\email{xbgao26@m.fudan.edu.cn}


\begin{document}
\begin{abstract}
Let $\Gamma\subset\mathrm{PU}(n,1)$ be a discrete, torsion-free subgroup acting on the unit ball $\mathbb{B}^n$ endowed with the Bergman metric of constant holomorphic sectional curvature $-4$. We prove the Dey--Kapovich conjecture in every dimension $n\ge 1$: if the critical exponent satisfies $\delta(\Gamma)<2$, then the quotient manifold $M=\mathbb{B}^n/\Gamma$ is Stein. In fact, $M$ is Stein whenever the Poincar\'e series of $\Gamma$ has finite first moment at $s=2$. When the injectivity radius of $M$ is bounded below by a positive constant, $M$ is also hyperconvex and Bergman complete.

Our proof rests on an upper bound for the boundary measure that an analytic disc centered in a thick part of $M$ can map into a fixed compact set. Combined with Poletsky--Rosay disc envelopes and Chen's orbital potential, this produces a smooth strictly plurisubharmonic function that is proper on every thick part; we then glue it with Stein exhaustions on the Margulis thin components. Independently of $\delta(\Gamma)$, we show that if $\Gamma$ preserves a totally real totally geodesic subspace $\mathbb{H}_{\mathbb{R}}^k\subset\mathbb{B}^n$ ($1\le k\le n$), then $M$ is Stein, hyperconvex, and Bergman complete, answering a question of B.-Y.~Chen. An analogous criterion holds for quotients of bounded symmetric domains admitting an equivariant antiholomorphic self-map.
\end{abstract}

\maketitle

{\setlength{\parskip}{1pt}\tableofcontents}

\section{Introduction}\label{sec:intro}

\subsection{The Dey--Kapovich conjecture}
Let $X=\HC^n$ denote complex hyperbolic $n$-space, realized as the unit ball $\B^n\subset\C^n$ equipped with the Bergman metric of constant holomorphic sectional curvature $-4$; its real sectional curvature lies in $[-4,-1]$. Let $\Gamma\subset\mathrm{PU}(n,1)=\Aut(\B^n)$ be a discrete, torsion-free subgroup, and let $\pi\colon X\to M=X/\Gamma$ be the universal covering map. We fix a basepoint $o\in X$, set $o_M=\pi(o)$, and write $\ell_\gamma=d_X(o,\gamma o)$ for $\gamma\in\Gamma$. Recall that the \emph{critical exponent} (or Poincar\'e exponent) of $\Gamma$ is
\begin{equation}\label{eq:crit-exp}
 \delta(\Gamma)=\inf\Big\{s>0:\sum_{\gamma\in\Gamma}e^{-s\ell_\gamma}<\infty\Big\}\in[0,2n].
\end{equation}

The relation between the critical exponent $\delta(\Gamma)$ and the complex-analytic properties of $M=\B^n/\Gamma$ has been studied by several authors. Dey and Kapovich \cite{DK} proved that $M$ is Stein when $\Gamma$ is convex-cocompact and $\delta(\Gamma)<2$, and conjectured that convex-cocompactness can be omitted \cite[Conjecture~2]{DK}. Sarem \cite{Sarem} (see also \cite{SaremThesis}) proved the conjecture for geometrically finite groups, for purely parabolic groups, and under a subexponential growth assumption on the Patterson--Sullivan density \cite[Theorems~1 and~3, Corollary~1.4]{Sarem}. Earlier, Chen \cite[Theorem~1]{Chen08} claimed that $M$ is Stein whenever the Poincar\'e series converges at $s=2$, introducing a smooth strictly plurisubharmonic orbital potential on $\B^n$, though the verification in \cite{Chen08} that projected balls are locally Stein is incomplete.

The following theorem settles the Dey--Kapovich conjecture in all dimensions $n\ge 1$, and includes the endpoint $\delta(\Gamma)=2$ under a first-moment condition.

\begin{mainthm}\label{main}
Let $\Gamma\subset\mathrm{PU}(n,1)$ be a discrete, torsion-free subgroup ($n\ge 1$). Suppose
\begin{equation}\label{moment}
 \sum_{\gamma\in\Gamma}(1+\ell_\gamma)e^{-2\ell_\gamma}<\infty ,
\end{equation}
which holds in particular if $\delta(\Gamma)<2$. Then $M=\B^n/\Gamma$ is Stein.
\end{mainthm}

The linear factor $1+\ell_\gamma$ in \eqref{moment} arises from covering a geodesic segment $[o,\gamma o]$ of length $\ell_\gamma$ by $\lfloor\ell_\gamma\rfloor+1$ unit balls. In Example~\ref{ex:endpoint} below we exhibit subgroups with $\delta(\Gamma)=2$ satisfying \eqref{moment}, so Theorem~\ref{main} is strictly stronger than the case $\delta(\Gamma)<2$.

When $M$ has positive injectivity radius, $\inf_{x\in M}\inj_M(x)>0$, a sharper boundary-return bound yields a smooth negative strictly plurisubharmonic exhaustion on $M$ that is bounded below and tends to $0$ at infinity; in particular, $M$ is hyperconvex and Bergman complete (Corollary~\ref{cor:hyperconvex}). The injectivity-radius assumption cannot be removed here: the punctured disc $\D^*=\B^1/\Z$ satisfies $\delta(\Z)=1<2$ but is not hyperconvex.

\subsection{Quotients preserving a totally real subspace and symmetric domains}
Independently of any assumption on the critical exponent, Chen \cite[Problem~(Q3)]{Chen13} asked whether $\B^n/\Gamma$ is Stein for every discrete, torsion-free subgroup $\Gamma\subset\mathrm{PO}(n,1)$. He proved this when the injectivity radius is positive \cite[Proposition~1.6]{Chen13}, and Sarem \cite[Theorems~1(b) and~3]{Sarem} (see also \cite{SaremThesis}) extended it to parabolic and geometrically finite subgroups preserving a totally real totally geodesic subspace. Our second main theorem answers Chen's question in full: the conclusion holds for every discrete, torsion-free subgroup preserving $\HR^k\subset\B^n$.

\begin{mainthm}\label{real-thm}
Let $\Gamma\subset\mathrm{PU}(n,1)$ be a discrete, torsion-free subgroup preserving a totally real totally geodesic subspace $\HR^k\subset\B^n$ ($1\le k\le n$). Then $M=\B^n/\Gamma$ admits a smooth negative strictly plurisubharmonic exhaustion bounded below and vanishing at infinity; consequently, $M$ is Stein, hyperconvex, and Bergman complete.
\end{mainthm}

A cocompact lattice in $\mathrm{PO}(k,1)$ has critical exponent $\delta(\Gamma)=k-1$, so taking $3\le k\le n$ in Theorem~\ref{real-thm} yields hyperconvex, Bergman-complete ball quotients with arbitrarily large critical exponent. In Section~\ref{symm-section}, we show that replacing the quadratic form by the Bergman diastasis gives a similar result on any bounded symmetric domain $\Omega$: if $G\subset\Aut(\Omega)$ is discrete, torsion-free, and commutes with an antiholomorphic self-map of $\Omega$, then $\Omega/G$ is Stein, hyperconvex, and Bergman complete (Proposition~\ref{symmetric-domain}).

\subsection{Proof overview and organization}
The proof of Theorem~\ref{main} proceeds in three stages, carried out in Sections~\ref{sec:disc-boundary}--\ref{thin-section}.

We first study the boundary return of analytic discs in $M$ (Section~\ref{sec:disc-boundary}). Given an analytic disc $f\colon\overline{\D}\to M$ centered at a point $x\in K_\epsilon$ with $r(x)=d_M(x,o_M)$ large, we lift $f$ to a disc $g\colon\overline{\D}\to\B^n$ normalized by $g(0)=0$. For a compact set $C\subset B_M(o_M,L)$, we decompose $f^{-1}(C)\cap\T$ according to the orbit balls $B_X(a,L)$ ($a\in\Gamma o$). Lemma~\ref{disc-ball} bounds both the boundary measure mapped into each ball $B_X(a,L)$ and its Euclidean distance to the radial point $\xi_a=a/|a|\in\partial\B^n$. Under \eqref{moment}, Lemma~\ref{segment} controls pairs $a\ne b$ whose geodesic segment $[a,b]$ meets $B_X(0,R)$. Using the mean-value identity $\int_\T g\,d\sigma=0$ together with $\mathrm{CAT}(-1)$ comparison, we show that $\sigma(f^{-1}(C)\cap\T)\le 3/4$ once $r(x)$ is sufficiently large (Proposition~\ref{disc-escape}), and a localized Poisson kernel argument lowers this limit to $0$ (Proposition~\ref{vanishing}).

Next, we construct plurisubharmonic exhaustions on the thick parts via disc envelopes (Section~\ref{sec:thick-psh}). Using Lemma~\ref{disc-ball} and the convergence of $\sum_{\gamma\in\Gamma}e^{-2\ell_\gamma}$, we verify that the Poletsky--Rosay envelope $u_\phi$ is continuous on $M$ (Lemma~\ref{continuity}). We then sum the envelopes of radial cutoff functions, add $e^v$ where $v<0$ is Chen's smooth strictly plurisubharmonic orbital potential, and apply Richberg's approximation theorem to obtain a smooth strictly plurisubharmonic function $\rho\ge 0$ on $M$ that is proper on every thick part $K_\epsilon$ (Proposition~\ref{prop:thick-exhaustion}).

Finally, we extend $\rho$ across the Margulis thin components (Section~\ref{thin-section}). Below half the Margulis constant, the thin part splits into at most countably many components $E_i$, and each $E_i$ embeds holomorphically via $j_i$ into the Stein quotient $N_i=X/P_i$ associated with its elementary stabilizer $P_i$. We cut off the shifted exhaustions $h_i\circ j_i+i$ on $E_i$ to form a smooth function $\Psi$ on $M$, and add $\Psi$ to a convex reparametrization $\lambda(\rho)$ chosen so that $i\partial\bar{\partial}(\lambda(\rho))$ dominates any negativity of $i\partial\bar{\partial}\Psi$ on compact slices of the transition band. This gives a global smooth strictly plurisubharmonic exhaustion $\Phi=\lambda(\rho)+\Psi$ on $M$, extending the finite-cusp gluing of \cite[\S3.1]{Sarem} and \cite[Theorem~1.4]{Chen13}.

Section~\ref{applications} deduces Corollary~\ref{cor:hyperconvex} from Proposition~\ref{vanishing}, examines commutator and abelian covers of embedded complex geodesics at $\delta(\Gamma)=2$, and records applications to $K(H,1)$ spaces, holomorphic periods and branched covers of compact ball quotients.

In Section~\ref{symm-section}, the proofs of Theorem~\ref{real-thm} and Proposition~\ref{symmetric-domain} use no assumption on $\delta(\Gamma)$. We pair a $\Gamma$-invariant K\"ahler potential $P\ge 0$ of bounded gradient, built either from the quadratic form $-Z_0^2+\sum_{j=1}^k Z_j^2$ for $\HR^k$ or from the Bergman diastasis $D(z,s(z))$ on a bounded symmetric domain $\Omega$, with a convolved distance function $R$ having globally bounded gradient and Hessian (Lemma~\ref{smooth-distance}). For suitable constants $A,a>0$, the function $-e^{-a(R+AP)}$ is a smooth bounded negative strictly plurisubharmonic exhaustion tending to $0$ at infinity. The section concludes with higher-rank examples on the Siegel upper half-space and conjugate-diagonal quotients.

\section{Boundary Geometry of Lifted Analytic Discs}\label{sec:disc-boundary}

Let $\D\subset\C$ be the unit disc, write $\T=\partial\D$, and let $\sigma$ be normalized arclength measure on $\T$, so that $\sigma(\T)=1$. Throughout the paper, an \emph{analytic disc} in a complex manifold $M$ means a holomorphic map $f\colon U\to M$ defined on an open neighborhood $U$ of $\overline{\D}$ in $\C$. After shrinking $U$, we may assume that $U=(1+\eta)\D$ for some $\eta>0$. Because $(1+\eta)\D$ is simply connected, any analytic disc $f$ in $M=X/\Gamma$ lifts uniquely to an analytic disc $g\colon(1+\eta)\D\to X$ once $y\in\pi^{-1}(f(0))$ is chosen. All balls $B_X(a,L)$ and $B_M(o_M,L)$ are closed balls for the curvature $-4$ hyperbolic metric. Put $r(x)=d_M(x,o_M)$ and $K_\epsilon=\{x\in M:\inj_M(x)\ge\epsilon\}$ ($\epsilon>0$).

\begin{lemma}\label{disc-ball}
Let $g\colon\overline{\D}\to X$ be an analytic disc with $g(0)=y$. For all $a\in X$ and $L>0$,
\begin{equation}\label{cap}
 \sigma\big\{\zeta\in\T:g(\zeta)\in B_X(a,L)\big\}\le e^{2L-2d_X(y,a)}.
\end{equation}
In ball coordinates on $X=\B^n$ with $y=0$, setting $\xi_a=a/|a|\in\partial\B^n$ for $a\ne 0$, every $z\in B_X(a,L)$ satisfies
\begin{equation}\label{visual}
 |z-\xi_a|\le 2e^{L-d_X(0,a)}.
\end{equation}
\end{lemma}

\begin{proof}
If $a=y$, then $e^{2L}>1$ and \eqref{cap} holds trivially. Assume now that $a\ne y$. Applying an isometry in $\mathrm{PU}(n,1)$, we may assume that $y=0\in\B^n$. Let $A=d_X(0,a)>0$, so that $|a|=\tanh A$. Consider the holomorphic map $q\colon\B^n\to\D$ defined by $q(z)=\langle z,\xi_a\rangle$, where the inner product is linear in the first variable. We have $q(a)=\tanh A$, and the Schwarz--Pick lemma gives $d_\D(q(z),q(a))\le d_X(z,a)$ for all $z\in\B^n$.

On the unit disc $\D$, the Poisson kernel $H(w)=\Rea\frac{1+w}{1-w}=\frac{1-|w|^2}{|1-w|^2}$ is positive and harmonic, with $H(0)=1$ and $H(q(a))=\frac{1+\tanh A}{1-\tanh A}=e^{2A}$. For $z\in B_X(a,L)$, we have $d_\D(q(z),q(a))\le L$, so Harnack's inequality for the curvature $-4$ metric $|dw|/(1-|w|^2)$ yields
\[
  H(q(z))\ge e^{-2d_\D(q(z),q(a))}H(q(a))\ge e^{2A-2L}.
\]
By the mean-value property for $H\circ q\circ g$ on $\overline{\D}$,
\[
  1=H(0)=\int_\T H(q(g(\zeta)))\,d\sigma(\zeta)
  \ge e^{2A-2L}\,\sigma\big\{\zeta\in\T:g(\zeta)\in B_X(a,L)\big\},
\]
giving \eqref{cap}.

For \eqref{visual}, note that $1-|w|^2=(1-|w|)(1+|w|)\le 2|1-w|$ on $\D$, so $H(w)\le 2/|1-w|$. Thus, for $z\in B_X(a,L)$,
\[
  |1-q(z)|\le \frac{2}{H(q(z))}\le 2e^{2L-2A}.
\]
From $|z|<1$ and $|\xi_a|=1$ we get
\[
  |z-\xi_a|^2=|z|^2+1-2\Rea\langle z,\xi_a\rangle\le 2\Rea(1-q(z))\le 2|1-q(z)|\le 4e^{2L-2A},
\]
and \eqref{visual} follows.
\end{proof}

\begin{lemma}\label{segment}
Fix $\epsilon,R>0$ and let $\Omega=\Gamma o$. There is a constant $C_{n,\epsilon,R}>0$ depending only on $n$, $\epsilon$ and $R$ such that for every $y\in X$ with $x=\pi(y)\in K_\epsilon$,
\begin{equation}\label{segment-tail}
 \sum_{\substack{a,b\in\Omega,\ a\ne b\\ [a,b]\cap B_X(y,R)\ne\varnothing}}
 e^{-2d_X(a,b)}
 \ \le\ C_{n,\epsilon,R}
 \sum_{\substack{\gamma\in\Gamma\setminus\{1\}\\ \ell_\gamma\ge 2(r(x)-R)}}
 (1+\ell_\gamma)e^{-2\ell_\gamma}.
\end{equation}
In particular, if \eqref{moment} holds (and thus whenever $\delta(\Gamma)<2$), the left-hand side tends to $0$ uniformly on $K_\epsilon$ as $r(x)\to\infty$.
\end{lemma}

\begin{proof}
The action of $\Gamma$ on $X$ is free, so every ordered pair $(a,b)$ of distinct points in $\Omega$ is written uniquely as $(a,b)=(\alpha o,\alpha\gamma o)$ with $\alpha\in\Gamma$ and $\gamma\in\Gamma\setminus\{1\}$. Then $d_X(a,b)=\ell_\gamma$, and $[a,b]\cap B_X(y,R)\ne\varnothing$ holds if and only if $\alpha$ lies in
\[
  A_\gamma=\big\{\alpha\in\Gamma:d_X(\alpha^{-1}y,[o,\gamma o])\le R\big\}.
\]
For $x=\pi(y)\in K_\epsilon$, every $\beta\in\Gamma\setminus\{1\}$ satisfies $d_X(y,\beta y)\ge 2\epsilon$. Any distinct $\alpha_1,\alpha_2\in\Gamma$ therefore satisfy
\[
  d_X(\alpha_1^{-1}y,\alpha_2^{-1}y)=d_X(y,\alpha_1\alpha_2^{-1}y)\ge 2\epsilon,
\]
so the closed balls $B_X(\alpha^{-1}y,\epsilon/2)$ ($\alpha\in\Gamma$) are pairwise disjoint.

Let $c\colon[0,\ell_\gamma]\to X$ be the unit-speed parametrization of the segment $[o,\gamma o]$, with $c(0)=o$ and $c(\ell_\gamma)=\gamma o$. Put $m=\lfloor\ell_\gamma\rfloor$ and choose the centers $w_k=c(k)\in[o,\gamma o]$, $k=0,1,\dots,m$.
For every $q=c(t)\in[o,\gamma o]$, the integer $k=\lfloor t\rfloor$ lies in $\{0,1,\dots,m\}$ and satisfies $0\le t-k<1$, so $d_X(q,w_k)<1$. Therefore
\[
  [o,\gamma o]\subset\bigcup_{k=0}^{m} B_X(w_k,1).
\]
Now let $\alpha\in A_\gamma$. By compactness of $[o,\gamma o]$, there is a point $q\in[o,\gamma o]$ with $d_X(\alpha^{-1}y,q)\le R$. Choosing $k$ such that $q\in B_X(w_k,1)$, the triangle inequality gives
\[
  d_X(\alpha^{-1}y,w_k)\le d_X(\alpha^{-1}y,q)+d_X(q,w_k)\le R+1.
\]
Hence, if we define
\[
  A_{\gamma,k}=\big\{\alpha\in\Gamma:\alpha^{-1}y\in B_X(w_k,R+1)\big\}\qquad(0\le k\le m),
\]
then
\[
  A_\gamma\subset\bigcup_{k=0}^{m}A_{\gamma,k}.
\]

Fix $k$. For each $\alpha\in A_{\gamma,k}$ and every $z\in B_X(\alpha^{-1}y,\epsilon/2)$, the triangle inequality gives
\[
  d_X(z,w_k)\le d_X(z,\alpha^{-1}y)+d_X(\alpha^{-1}y,w_k)\le R+1+\frac{\epsilon}{2}.
\]
Consequently,
\[
  \bigsqcup_{\alpha\in A_{\gamma,k}} B_X\bigl(\alpha^{-1}y,\epsilon/2\bigr)\subset B_X\bigl(w_k,R+1+\epsilon/2\bigr),
\]
where the union on the left is disjoint. By $\mathrm{PU}(n,1)$-homogeneity, the volume $V_n(r)=\mathrm{vol}\bigl(B_X(w,r)\bigr)$ is independent of $w\in X$. Comparing volumes gives $(\# A_{\gamma,k})\,V_n(\epsilon/2)\le V_n(R+1+\epsilon/2)$, so $\# A_{\gamma,k}\le C_{n,\epsilon,R}:=V_n(R+1+\epsilon/2)/V_n(\epsilon/2)$ and
\[
  \# A_\gamma \le \sum_{k=0}^{m}\# A_{\gamma,k} \le (m+1)\,C_{n,\epsilon,R} \le C_{n,\epsilon,R}(1+\ell_\gamma).
\]

Now suppose $p\in[a,b]\cap B_X(y,R)$. With $\pi(a)=\pi(b)=o_M$ and $\pi(y)=x$, the triangle inequality gives $d_X(a,p)\ge d_X(a,y)-d_X(y,p)\ge r(x)-R$ and likewise $d_X(b,p)\ge r(x)-R$, so
\[
  \ell_\gamma=d_X(a,b)=d_X(a,p)+d_X(p,b)\ge 2(r(x)-R).
\]
Thus $A_\gamma=\varnothing$ whenever $\ell_\gamma<2(r(x)-R)$. Using the bijection $(a,b)=(\alpha o,\alpha\gamma o)$ with $\alpha\in A_\gamma$ and $\gamma\in\Gamma\setminus\{1\}$, we obtain
\begin{align*}
  \sum_{\substack{a,b\in\Omega,\ a\ne b\\ [a,b]\cap B_X(y,R)\ne\varnothing}} e^{-2d_X(a,b)}
  &=\sum_{\gamma\in\Gamma\setminus\{1\}}\ \sum_{\alpha\in A_\gamma} e^{-2\ell_\gamma}
  =\sum_{\gamma\in\Gamma\setminus\{1\}}(\# A_\gamma)\,e^{-2\ell_\gamma} \\
  &=\sum_{\substack{\gamma\in\Gamma\setminus\{1\}\\ \ell_\gamma\ge 2(r(x)-R)}}(\# A_\gamma)\,e^{-2\ell_\gamma}
  \le C_{n,\epsilon,R}\sum_{\substack{\gamma\in\Gamma\setminus\{1\}\\ \ell_\gamma\ge 2(r(x)-R)}}(1+\ell_\gamma)e^{-2\ell_\gamma},
\end{align*}
which proves \eqref{segment-tail}. Note that if $\delta(\Gamma)<2$, we can choose $t\in(\delta(\Gamma),2)$ and a constant $C_t>0$ such that $(1+u)e^{-2u}\le C_t e^{-tu}$ for all $u\ge 0$; hence \eqref{moment} holds, and the right-hand side of \eqref{segment-tail} tends to $0$ uniformly on $K_\epsilon$ as $r(x)\to\infty$.
\end{proof}

Before proving the next two propositions, we fix some notation. Let $C\subset M$ be a compact subset, and choose $L>0$ such that $C\subset B_M(o_M,L)$. Given an analytic disc $f\colon\overline{\D}\to M$ centered at $x=f(0)$, we lift $f$ to a disc $g\colon\overline{\D}\to X$ with $g(0)=y\in\pi^{-1}(x)$. Applying an element $T\in\mathrm{PU}(n,1)$ that maps $y$ to $0\in\B^n$, and replacing $o$ by $T(o)$ and $\Gamma$ by $T\Gamma T^{-1}$ without changing any displacement length $\ell_\gamma$, we may assume that $g(0)=0$. We then have
\[
  d_M(\pi(z),o_M)=\min_{a\in\Omega}d_X(z,a)\qquad(z\in X),
\]
and in particular $d_X(0,a)\ge r(x)$ for every $a\in\Omega$.

Let $E=\{\zeta\in\T:f(\zeta)\in C\}$. Then $g(E)\subset\pi^{-1}(B_M(o_M,L))=\bigcup_{a\in\Omega}B_X(a,L)$. We fix an enumeration of the countable set $\Omega$ and assign each $\zeta\in E$ to the first point $a\in\Omega$ for which $g(\zeta)\in B_X(a,L)$. This gives a Borel partition $E=\bigsqcup_{a\in\Omega}E_a$, with only finitely many nonempty pieces as $g(\T)$ is compact and $\Omega$ is locally finite. Set
\[
  \beta_a=\sigma(E_a),\qquad m=\sum_{a\in\Omega}\beta_a=\sigma(E),\qquad (v,w)_\R=\Rea\langle v,w\rangle,
\]
and, for $R>0$,
\[
  M_R=\sum_{\substack{a,b\in\Omega,\ a\ne b\\ [a,b]\cap B_X(0,R)\ne\varnothing}}\beta_a\beta_b.
\]
By \eqref{cap}, we have $\beta_a\le e^{2L-2d_X(0,a)}$ for each $a\in\Omega$. Together with the triangle inequality $d_X(0,a)+d_X(0,b)\ge d_X(a,b)$, this implies $\beta_a\beta_b\le e^{4L-2d_X(a,b)}$. When $x\in K_\epsilon$, Lemma~\ref{segment} therefore gives
\begin{equation}\label{pair-upper}
  M_R\le e^{4L} C_{n,\epsilon,R}
  \sum_{\substack{\gamma\in\Gamma\setminus\{1\}\\ \ell_\gamma\ge 2(r(x)-R)}}(1+\ell_\gamma)e^{-2\ell_\gamma}
\end{equation}
for every $R>0$.

\begin{proposition}\label{disc-escape}
Assume \eqref{moment} (in particular, this holds if $\delta(\Gamma)<2$). For every compact subset $C\subset M$ and every $\epsilon>0$, there exists a radius $T(C,\epsilon)>0$ such that every analytic disc $f\colon\overline{\D}\to M$ with center $x=f(0)\in K_\epsilon$ and $r(x)\ge T(C,\epsilon)$ satisfies
\begin{equation}\label{eq:three-quarters}
  \sigma\big\{\zeta\in\T:f(\zeta)\in C\big\}\le \frac{3}{4}.
\end{equation}
\end{proposition}

\begin{proof}
We use the normalized lift $g$, the partition $E=\bigsqcup_{a\in\Omega}E_a$, and the notation $L,\beta_a,m,M_R$ introduced above, with $C\subset B_M(o_M,L)$ and $f$ centered at $x\in K_\epsilon$. Suppose, for a contradiction, that $m>3/4$, and assume that $r(x)\ge L+\log 16$. Then $d_X(0,a)\ge r(x)>0$, so $a\ne 0$ for all $a\in\Omega$. By the visual estimate \eqref{visual},
\[
  |g(\zeta)-\xi_a|\le 2e^{L-r(x)}\le \frac18
  \qquad\text{for all }\zeta\in E_a.
\]
The map $g\colon\overline{\D}\to\B^n\subset\C^n$ is holomorphic with $g(0)=0$, so the mean-value theorem gives $\int_\T g\,d\sigma=0$. Using $|g(\zeta)|<1$ on $\T\setminus E$, we estimate
\begin{align*}
  \left|\sum_{a\in\Omega}\beta_a\xi_a\right|
  &=\left|\sum_{a\in\Omega}\int_{E_a}(\xi_a-g)\,d\sigma - \int_{\T\setminus E}g\,d\sigma\right| \\
  &\le \sum_{a\in\Omega}\int_{E_a}|\xi_a-g|\,d\sigma + \int_{\T\setminus E}|g|\,d\sigma
  \le \frac{m}{8}+(1-m).
\end{align*}
With $m>3/4$, this gives
\[
  \left|\sum_{a\in\Omega}\beta_a\xi_a\right|
  < 1-\frac{7}{8}\cdot\frac{3}{4} = \frac{11}{32} < \frac{3}{8}.
\]
Expanding the squared norm over all ordered pairs $(a,b)\in\Omega\times\Omega$, we obtain
\begin{equation}\label{spread}
  \sum_{a,b\in\Omega}\beta_a\beta_b\bigl(1-(\xi_a,\xi_b)_\R\bigr)
  =m^2-\left|\sum_{a\in\Omega}\beta_a\xi_a\right|^2
  > \left(\frac{3}{4}\right)^2-\left(\frac{3}{8}\right)^2
  =\frac{27}{64}.
\end{equation}

We next relate the Euclidean angle between $\xi_a$ and $\xi_b$ to the distance from $0$ to the geodesic segment $[a,b]$. We claim that for every $R>0$,
\begin{equation}\label{angle}
  [a,b]\cap B_X(0,R)=\varnothing
  \quad\Longrightarrow\quad
  1-(\xi_a,\xi_b)_\R\le 2\operatorname{sech}^2 R .
\end{equation}
The claim is immediate if $a=b$, so we assume that $a\ne b$. Note that $a,b\ne 0$, for otherwise $0\in[a,b]$. Consider the geodesic triangle $\triangle 0ab$ in $X$. At the origin $0$, the Bergman metric agrees with the Euclidean inner product and the segments $[0,a]$ and $[0,b]$ have unit tangent vectors $\xi_a$ and $\xi_b$. Hence the angle at $0$ is $\theta=\arccos((\xi_a,\xi_b)_\R)$. As the real sectional curvature of $X$ is bounded above by $-1$, the space $X$ is $\mathrm{CAT}(-1)$. Let $\triangle 0'a'b'\subset\HR^2$ be a comparison triangle in the hyperbolic plane of curvature $-1$ with the same side lengths as $\triangle 0ab$. By Alexandrov--Toponogov comparison, we have $\theta\le\theta':=\angle_{0'}(a',b')$ and $d_{\HR^2}(0',p')\ge d_X(0,p)>R$ for every pair of corresponding points $p'\in[a',b']$ and $p\in[a,b]$. If $q'\in[a',b']$ minimizes distance to $0'$, then $D:=d_{\HR^2}(0',q')\ge R$, and the perpendicular to $0'q'$ at $q'$ separates $0'$ from $[a',b']$. The angle-of-parallelism formula gives $\theta'/2\le\arcsin(\operatorname{sech}D)$, whence
\[
  1-(\xi_a,\xi_b)_\R
  =1-\cos\theta
  =2\sin^2(\theta/2)
  \le 2\operatorname{sech}^2 D
  \le 2\operatorname{sech}^2 R.
\]

Now set $R=3$ in \eqref{spread}. The terms with $a=b$ vanish. Pairs whose segment misses $B_X(0,3)$ contribute at most $2m^2\operatorname{sech}^2 3\le 2\operatorname{sech}^2 3<1/8$, because $\cosh 3>10$. Every remaining pair satisfies $1-(\xi_a,\xi_b)_\R\le 2$. From \eqref{spread} we obtain
\[
  \frac{27}{64}<\frac18+2M_3,
  \qquad\text{so}\qquad
  M_3>\frac{19}{128}.
\]
On the other hand, by \eqref{moment} and \eqref{pair-upper} there exists $T(C,\epsilon)\ge L+\log 16$ such that $M_3<1/8$ for every $r(x)\ge T(C,\epsilon)$. This contradiction proves \eqref{eq:three-quarters}.
\end{proof}

For any compact $C\subset M$ and $x\in M$, put
\begin{equation}\label{eq:bC-def}
  b_C(x)=\sup\Big\{\sigma\big(\{\zeta\in\T:f(\zeta)\in C\}\big): f\colon\overline{\D}\to M\text{ analytic disc},\ f(0)=x\Big\}.
\end{equation}

\begin{proposition}\label{vanishing}
Under \eqref{moment}, for every compact set $C\subset M$ and every $\epsilon>0$,
\[
  \lim_{r(x)\to\infty,\,x\in K_\epsilon} b_C(x)=0.
\]
\end{proposition}

\begin{proof}
Keep the notation $g,L,E_a,\beta_a,m,M_R$ from before Proposition~\ref{disc-escape}, with $C\subset B_M(o_M,L)$. It is enough to consider $r(x)>L$ and an analytic disc $f\colon\overline{\D}\to M$ with $f(0)=x$ whose returning boundary measure $m=\sum_{a\in\Omega}\beta_a$ is positive. For $R\ge3$ and $a\in\Omega$, put
\[
  J_R(a)=\big\{b\in\Omega\setminus\{a\}:[a,b]\cap B_X(0,R)\ne\varnothing\big\}.
\]
Since $M_R=\sum_{a\in\Omega}\beta_a\sum_{b\in J_R(a)}\beta_b$ and $\sum_{a\in\Omega}\beta_a=m>0$, there exists an orbit point $a_*\in\Omega$ with $\beta_{a_*}>0$ and
\[
  \sum_{b\in J_R(a_*)}\beta_b\le \frac{M_R}{m}.
\]
For $b=a_*$ we have $\xi_b-\xi_{a_*}=0$. If $b\notin J_R(a_*)$ and $b\ne a_*$, then $[a_*,b]\cap B_X(0,R)=\varnothing$, so \eqref{angle} gives
\[
  |\xi_b-\xi_{a_*}|=\sqrt{2\bigl(1-(\xi_b,\xi_{a_*} )_\R\bigr)}
  \le 2\operatorname{sech} R.
\]
Combining this with the visual bound \eqref{visual}, we see that, for every $b\notin J_R(a_*)$ and every $\zeta\in E_b$, the point $g(\zeta)$ lies within Euclidean distance
\begin{equation}\label{eq:h-radius}
  h=2\operatorname{sech} R + 2e^{L-r(x)}
\end{equation}
of the fixed unit vector $\xi_{a_*}\in\partial\B^n$.

We claim that, for any analytic disc $g\colon\overline{\D}\to\B^n$ with $g(0)=0$, any unit vector $\xi\in\partial\B^n$ and any $h>0$,
\begin{equation}\label{eq:cap-bound}
  \sigma\big\{\zeta\in\T:|g(\zeta)-\xi|\le h\big\}\le 4h.
\end{equation}
If $h\ge1$, then $4h\ge1$ and \eqref{eq:cap-bound} is trivial. For $0<h<1$, set $s=1-h$ and $w(\zeta)=\langle g(\zeta),\xi\rangle$. Then $w$ maps $\overline{\D}$ holomorphically into $\D$ with $w(0)=0$, so the positive harmonic function
\[
  P(\zeta)=\Rea\frac{1+sw(\zeta)}{1-sw(\zeta)}
  =\frac{1-|sw(\zeta)|^2}{|1-sw(\zeta)|^2}
\]
satisfies $\int_\T P\,d\sigma=P(0)=1$. If $|g(\zeta)-\xi|\le h$, the Cauchy--Schwarz inequality gives $|1-w(\zeta)|=|\langle\xi-g(\zeta),\xi\rangle|\le h$, and therefore
\[
  |1-sw(\zeta)|\le h+sh\le 2h,
  \qquad
  1-|sw(\zeta)|^2\ge 1-s^2=h(2-h)\ge h.
\]
Hence $P(\zeta)\ge h/(2h)^2=1/(4h)$ on $\{|g(\zeta)-\xi|\le h\}$. Integrating $P$ over $\T$, we get
\[
  1=\int_\T P\,d\sigma
  \ge \frac{1}{4h}\,\sigma\big\{\zeta\in\T:|g(\zeta)-\xi|\le h\big\},
\]
which gives \eqref{eq:cap-bound}.

Applying \eqref{eq:cap-bound} with $\xi=\xi_{a_*}$ and $h$ as in \eqref{eq:h-radius}, and splitting
\[
  E=\bigcup_{b\notin J_R(a_*)}E_b\ \cup\ \bigcup_{b\in J_R(a_*)}E_b,
\]
we obtain
\[
  m\le 4h+\sum_{b\in J_R(a_*)}\beta_b
  \le 4h+\frac{M_R}{m}.
\]
If $m>\sqrt{M_R}$, then $M_R/m<\sqrt{M_R}$, so $m<4h+\sqrt{M_R}$; otherwise $m\le\sqrt{M_R}$. Thus, in all cases,
\begin{equation}\label{eq:m-bound-h-MR}
  m\le 4h+\sqrt{M_R}.
\end{equation}
Fix $R\ge3$. Under \eqref{moment}, the estimate \eqref{pair-upper} shows that $M_R\to0$ uniformly on $K_\epsilon$ as $r(x)\to\infty$. Taking the supremum over all analytic discs centered at $x$, and then the limit superior as $r(x)\to\infty$ in $K_\epsilon$, gives
\[
  \limsup_{r(x)\to\infty,\,x\in K_\epsilon}b_C(x)\le 8\operatorname{sech} R.
\]
Letting $R\to\infty$ proves the proposition.
\end{proof}

\begin{remark}
Boundary hitting proportions of analytic discs appear in the theory of disc functionals and relative extremal functions \cite{LS98,ES}; under a compact-hull assumption, Drinovec Drnov\v{s}ek and Forstneri\v{c} \cite[Corollary~1.4]{DDF} characterize plurisubharmonic hulls in these terms. For geodesic geometry, related estimates for ideal endpoints of geodesics avoiding a ball appear in \cite[\S4.4, (4.3)]{CMW}, and arclength distributions along based geodesic segments under a finite mixing Bowen--Margulis measure are studied in \cite[Theorem~1]{PP}. In contrast, Propositions~\ref{disc-escape} and~\ref{vanishing} pair interior orbit points in $\Gamma o$ along a single lifted disc and need neither compact hulls nor mixing.
\end{remark}

\section{Poletsky--Rosay Envelopes and Thick-Part Exhaustions}\label{sec:thick-psh}

Let $\phi\colon M\to[0,1]$ be a continuous function with $\phi\equiv 1$ outside a compact subset of $M$. Its \emph{Poisson envelope} is defined by
\begin{equation}\label{eq:u-phi-def}
  u_\phi(x)=\inf\left\{\int_\T \phi(f(\zeta))\,d\sigma(\zeta): f\colon\overline{\D}\to M\text{ is an analytic disc with }f(0)=x\right\}.
\end{equation}
The envelope $u_\phi$ was introduced by Poletsky \cite{Pol91,Pol93} on domains in $\C^n$ and shown to be plurisubharmonic for upper semicontinuous $\phi$ on arbitrary complex manifolds by L\'arusson--Sigurdsson \cite{LS98,LS03} and Rosay \cite{Rosay} (see also \cite{ES,DDF}). Constant discs give $0\le u_\phi\le\phi\le 1$, so $u_\phi\in\PSH(M)$. In general $u_\phi$ is only upper semicontinuous, but convergence of the Poincar\'e series at $s=2$ makes $u_\phi$ continuous.

\begin{lemma}\label{continuity}
If $\sum_{\gamma\in\Gamma}e^{-2\ell_\gamma}<\infty$, then $u_\phi$ is continuous on $M$.
\end{lemma}

\begin{proof}
Fix a point $y\in X$ and let $y'\to y$ in $X$. For each $y'$, let $h=h_{y,y'}\in\mathrm{PU}(n,1)$ be the hyperbolic transvection along the segment $[y,y']$ that maps $y$ to $y'$. Then $h\to\mathrm{id}_X$ and $h^{-1}\to\mathrm{id}_X$ uniformly on compact subsets of $X$ as $y'\to y$. Composition $g\mapsto h\circ g$ is a bijection between lifted analytic discs centered at $y$ and lifted analytic discs centered at $y'$. Put $\widetilde{\phi}=\phi\circ\pi\colon X\to[0,1]$, and choose $L>0$ so large that the support of $1-\widetilde{\phi}$ is contained in $\bigcup_{a\in\Omega}B_X(a,L)$.

Assume that $d_X(y',y)\le1$. By the triangle inequality, for every $a=\gamma o\in\Omega$, we have $d_X(y',a)\ge \ell_\gamma-d_X(o,y)-1$. Consequently,
\[
  \sum_{a\in\Omega}e^{2L-2d_X(y',a)}
  \le e^{2L+2+2d_X(o,y)}\sum_{\gamma\in\Gamma}e^{-2\ell_\gamma}<\infty.
\]
Given $\eta>0$, we may therefore choose a finite subset $F\subset\Omega$, depending only on $y$ and $\eta$, such that
\[
  \sum_{a\in\Omega\setminus F}e^{2L-2d_X(y',a)}<\eta
  \qquad\text{for every }y'\in B_X(y,1).
\]
By Lemma~\ref{disc-ball} \eqref{cap}, for any lifted disc $g$ centered at $y$, the set of parameters $\zeta\in\T$ for which $g(\zeta)$, respectively $h(g(\zeta))$, belongs to $\bigcup_{a\in\Omega\setminus F}B_X(a,L)$ has measure at most $\eta$. Note that $F$ is independent of $y'\in B_X(y,1)$ and of the disc $g$.

The union $Q=\bigcup_{a\in F}B_X(a,L)$ is compact in $X$. By uniform continuity of $\widetilde{\phi}$ on compact sets and uniform convergence $h,h^{-1}\to\mathrm{id}_X$ on $Q$, the quantity $|\widetilde{\phi}(hz)-\widetilde{\phi}(z)|$ tends uniformly to zero as $y'\to y$ whenever $z\in Q$ or $hz\in Q$. Take $\zeta\in\T$ outside the two omitted tail sets, each of measure at most $\eta$. Either $g(\zeta)\in Q$ or $h(g(\zeta))\in Q$, in which case uniform continuity applies, or neither point belongs to $\bigcup_{a\in\Omega}B_X(a,L)$, in which case $\widetilde{\phi}(g(\zeta))=\widetilde{\phi}(h(g(\zeta)))=1$. From $0\le\widetilde{\phi}\le 1$ we obtain
\[
  \left|\int_\T\widetilde{\phi}(h(g(\zeta)))\,d\sigma(\zeta)
  -\int_\T\widetilde{\phi}(g(\zeta))\,d\sigma(\zeta)\right|
  \le 2\eta+o_{y'\to y}(1),
\]
uniformly over all lifted discs $g$ centered at $y$. Taking the infimum over $g$ and letting $\eta\to 0$, we conclude that $u_\phi(\pi(y'))\to u_\phi(\pi(y))$.
\end{proof}

\begin{proposition}\label{prop:thick-exhaustion}
Assume \eqref{moment}. Then there exists a smooth strictly plurisubharmonic function $\rho\colon M\to[0,\infty)$ that is proper on $K_\epsilon$ for every $\epsilon>0$, in the sense that $\lim_{r(x)\to\infty,\,x\in K_\epsilon}\rho(x)=+\infty$.
\end{proposition}

\begin{proof}
For each integer $j\ge 1$, we choose a continuous function $\phi_j\colon M\to[0,1]$ such that $\phi_j(x)=0$ when $r(x)\le j$ and $\phi_j(x)=1$ when $r(x)\ge j+1$, and we set $u_j=u_{\phi_j}$. By Lemma~\ref{continuity} and the Poletsky--Rosay theorem, each $u_j$ is continuous and plurisubharmonic on $M$ with $0\le u_j\le\phi_j$, and in particular $u_j$ vanishes on $\{x\in M:r(x)\le j\}$.

As $M$ is complete, each closed ball $C_j=\{x\in M:r(x)\le j+1\}$ is compact. Fix $\epsilon>0$ and $j\ge 1$, and let $x\in K_\epsilon$ satisfy $r(x)\ge T(C_j,\epsilon)$. For any analytic disc $f\colon\overline{\D}\to M$ centered at $x$, Proposition~\ref{disc-escape} gives $\sigma(f^{-1}(C_j)\cap\T)\le 3/4$. Since $\phi_j\ge 0$ and $\phi_j=1$ outside $C_j$, we have
\[
  \int_\T \phi_j(f(\zeta))\,d\sigma(\zeta)
  \ge \sigma\bigl(\T\setminus f^{-1}(C_j)\bigr)
  \ge 1-\frac{3}{4}=\frac{1}{4},
\]
and taking the infimum over $f$ shows that $u_j(x)\ge 1/4$. Consider the series
\begin{equation}\label{eq:u-sum}
  u(x)=\sum_{j=1}^\infty u_j(x).
\end{equation}
On any ball $\{x\in M:r(x)\le k\}$, all terms with $j\ge k$ vanish, so the sum is locally finite on $M$ and defines a continuous, nonnegative plurisubharmonic function $u$ on $M$. Given $k\ge 1$, whenever $x\in K_\epsilon$ satisfies $r(x)\ge\max_{1\le j\le k}T(C_j,\epsilon)$ we have $u_j(x)\ge 1/4$ for $1\le j\le k$, and hence $u(x)\ge k/4$. It follows that $u(x)\to+\infty$ as $r(x)\to\infty$ in $K_\epsilon$.

We now work in ball coordinates with $o=0$ and consider Chen's orbital potential \cite[\S3.3]{Chen08} (cf.\ \cite[\S3]{DK}):
\begin{equation}\label{eq:chen-v}
  v(z)=\sum_{\gamma\in\Gamma}\bigl(|\gamma^{-1}z|^2-1\bigr)\qquad(z\in\B^n).
\end{equation}
Write $a=\gamma o$. By the ball automorphism identity,
\[
  1-|\gamma^{-1}z|^2=\frac{(1-|z|^2)(1-|a|^2)}{|1-\langle z,a\rangle|^2}.
\]
On any closed ball $\{|z|\le r_0\}$ ($0<r_0<1$), we have $|1-\langle z,a\rangle|\ge 1-r_0>0$ uniformly in $a\in\B^n$. For every real multi-index $\alpha$, there is a constant $C_{\alpha,r_0}>0$, independent of $\gamma$, such that
\[
  \sup_{|z|\le r_0}\bigl|D^\alpha\bigl(1-|\gamma^{-1}z|^2\bigr)\bigr|
  \le C_{\alpha,r_0}(1-|a|^2)
  =C_{\alpha,r_0}\operatorname{sech}^2\ell_\gamma
  \le 4C_{\alpha,r_0}e^{-2\ell_\gamma}.
\]
The convergence $\sum_{\gamma\in\Gamma}e^{-2\ell_\gamma}<\infty$ implies that \eqref{eq:chen-v} converges in $C^\infty_{\mathrm{loc}}(\B^n)$ to a smooth $\Gamma$-invariant function $v<0$. Every summand is plurisubharmonic and the $\gamma=1$ term $|z|^2-1$ is strictly plurisubharmonic; $v$ descends to a smooth strictly plurisubharmonic function on $M$. Then $e^v+u$ is continuous, strictly plurisubharmonic on $M$, and proper on every $K_\epsilon$. By Richberg's approximation theorem \cite[Satz~4.2]{Richberg}, there exists a smooth strictly plurisubharmonic function $\widetilde{\rho}$ on $M$ with $|\widetilde{\rho}-(e^v+u)|<1$. Setting $\rho=\widetilde{\rho}+1$ gives $\rho\ge 0$ with all stated properties.
\end{proof}

\section{Extension Across the Thin Components and Proof of Theorem~\ref{main}}\label{thin-section}

We recall the Margulis lemma in $X=\HC^n$ (see Ballmann--Gromov--Schroeder \cite[\S\S8, 10]{BGS85} and Kapovich \cite[\S4, Corollary~4]{Kapovich}).

\begin{lemma}[Margulis lemma]\label{lem:margulis}
There exists a constant $\mu_n>0$ depending only on $n$ (the \emph{Margulis constant}) such that for every discrete, torsion-free subgroup $\Gamma\subset\mathrm{PU}(n,1)$, with $M=X/\Gamma$ and $\pi\colon X\to M$, the following hold:
\begin{enumerate}
 \item For every $y\in X$, the subgroup
 \[
  \Gamma_{\mu_n}(y)=\big\langle \gamma\in\Gamma : d_X(y,\gamma y)<\mu_n \big\rangle
 \]
 is virtually nilpotent, hence elementary.
 \item For every $\epsilon\in(0,\mu_n/2)$, let $U_\epsilon=\{x\in M:\inj_M(x)<\epsilon\}$, so that
 \[
  \pi^{-1}(U_\epsilon)=\Bigl\{y\in X:\inf_{\gamma\in\Gamma\setminus\{1\}}d_X(y,\gamma y)<2\epsilon\Bigr\}.
 \]
 Each connected component $W$ of $\pi^{-1}(U_\epsilon)$ is stabilized by an elementary subgroup $P=\{\gamma\in\Gamma:\gamma W=W\}$ containing $\Gamma_{2\epsilon}(y)$ for all $y\in W$.
\end{enumerate}
\end{lemma}

Each connected component of $U_\epsilon$ is a \emph{Margulis thin component} (a parabolic cusp or a Margulis tube). In general $U_\epsilon$ may have countably many components; we extend the finite-cusp gluing of Sarem \cite[\S3.1]{Sarem} (cf.\ Chen \cite[Theorem~1.4]{Chen13}) to this setting.

\begin{proof}[Proof of Theorem~\ref{main}]
Choose thresholds $0<\epsilon_1<\epsilon_2<\epsilon_3<\mu_n/2$, where $\mu_n>0$ is the Margulis constant of Lemma~\ref{lem:margulis}. By continuity of $\inj_M$ on $M$, the thick set $K=K_{\epsilon_1}=\{\inj_M\ge\epsilon_1\}$ is closed, and the $\epsilon_3$-thin part $U=U_{\epsilon_3}=\{\inj_M<\epsilon_3\}\subset M$ is open. Let $\rho\ge0$ be the smooth strictly plurisubharmonic function on $M$ given by Proposition~\ref{prop:thick-exhaustion}; it is proper on $K$. If $U=\varnothing$, then $K=M$, and $\rho$ is already a smooth strictly plurisubharmonic exhaustion function on $M$, so $M$ is Stein. Henceforth assume that $U\ne\varnothing$.

\medskip
\noindent\textbf{Step 1: Structure and Steinness of the elementary covers.}
The manifold $M$ is connected and second-countable, so the open set $U=U_{\epsilon_3}$ is a union of at most countably many Margulis thin components $\{E_i\}_{i\in I}$, where $I$ is a nonempty subset of $\Z_{\ge1}$. For each $i\in I$, choose a connected component $W_i$ of $\pi^{-1}(E_i)\subset X$ and let
\[
  P_i=\big\{\gamma\in\Gamma:\gamma W_i=W_i\big\}
\]
be its stabilizer in $\Gamma$. As $E_i$ is a connected component of $U$, $W_i$ is a connected component of $\pi^{-1}(U)$. By Lemma~\ref{lem:margulis}(2), applied with $\epsilon=\epsilon_3$, the group $P_i$ is an elementary subgroup of $\Gamma$ containing $\Gamma_{2\epsilon_3}(y)$ for every $y\in W_i$. Choosing any $y\in W_i\subset\pi^{-1}(U)$, there exists $\gamma\in\Gamma\setminus\{1\}$ with $d_X(y,\gamma y)<2\epsilon_3$. Then $\gamma\in\Gamma_{2\epsilon_3}(y)\subset P_i$, and $P_i$ is nontrivial.

Put $N_i=X/P_i$. Being discrete and torsion-free, every nontrivial elementary subgroup of $\Gamma$ is either parabolic or contains a hyperbolic element. We show that $N_i$ is Stein in both cases.
\begin{itemize}
 \item \emph{Case 1: $P_i$ is parabolic, so that $E_i$ is a parabolic cusp.}
 The Poincar\'e series of $P_i$ is a subseries of that of $\Gamma$. Under \eqref{moment}, the Poincar\'e series of $\Gamma$, and hence that of $P_i$, converges at $s=2$. For a nontrivial discrete parabolic subgroup $P\subset\mathrm{PU}(n,1)$, the Poincar\'e series diverges at the critical exponent $\delta(P)$; for parabolic groups in rank-one symmetric spaces, see Dal'Bo--Peign\'e--Picaud--Sambusetti \cite[Remark~1.5(ii)]{DPPS}, the nilpotent-lattice integral in Corlette--Iozzi \cite[Lemma~3.4 and proof of Lemma~3.5]{CI}, and the reduction for general parabolics of $\mathrm{PU}(n,1)$ in Sarem \cite[\S\S2.2--2.3]{Sarem}. Convergence of the Poincar\'e series of $P_i$ at $2$ therefore forces $\delta(P_i)<2$. By Sarem's theorem \cite[Theorem~3(a),(b)]{Sarem}, the group $P_i$ is virtually abelian and $N_i=X/P_i$ is Stein.
 \item \emph{Case 2: $P_i$ contains a hyperbolic element, so that $E_i$ is a Margulis tube.}
 An elementary, torsion-free group containing a hyperbolic element preserves the unique geodesic axis $L$ joining its two limit points on $\partial X$. Note that $P_i$ acts freely on $X$. Indeed, if $\gamma\in P_i$ fixes some $x_0\in X$, then $\gamma\in\operatorname{Stab}_{\mathrm{PU}(n,1)}(x_0)\simeq\mathrm{U}(n)$. By discreteness of $P_i$ and compactness of $\mathrm{U}(n)$, the group $P_i\cap\operatorname{Stab}_{\mathrm{PU}(n,1)}(x_0)$ is finite; torsion-freeness of $P_i$ then forces $\gamma=1$.

 An isometry of $X$ preserving $L$ either translates along $L$ or reverses its orientation, in which case it fixes a point of $L$. Freeness of the action rules out the second case. Every nontrivial $\gamma\in P_i$ translates along $L$ with strictly positive translation length, and $P_i$ acts faithfully on $L$ by translations. Fix an orientation of $L$ and let $\tau(\gamma)\in\R$ denote the signed translation length of $\gamma$ along $L$. Then $\tau\colon P_i\to(\R,+)$ is an injective homomorphism ($\ker\tau=\{1\}$). By proper discontinuity, $\tau(P_i)$ has no accumulation point in $\R$; it is a nontrivial discrete subgroup of $(\R,+)$, and $P_i\simeq\tau(P_i)\simeq\Z$. In particular, $P_i$ is infinite cyclic and hyperbolic, hence convex-cocompact with $\delta(P_i)=0<2$, and $N_i=X/P_i$ is Stein by \cite[Theorem~1]{DK}.
\end{itemize}

\medskip
\noindent\textbf{Step 2: Embeddings of the thin components.}
Let $p_i\colon N_i=X/P_i\to M=X/\Gamma$ be the natural covering map. We claim that $p_i$ maps the open subset $W_i/P_i\subset N_i$ biholomorphically onto $E_i$. As $W_i$ is a connected component of $\pi^{-1}(E_i)$, path lifting shows that $\pi(W_i)=E_i$, so the restriction $p_i|_{W_i/P_i}\colon W_i/P_i\to E_i$ is surjective. To check injectivity, suppose two points of $W_i$ have the same image in $E_i$, and let $\gamma\in\Gamma$ be the deck transformation carrying one to the other. Then $\gamma W_i\cap W_i\ne\varnothing$. Because $\gamma$ is a homeomorphism of $X$ preserving $\pi^{-1}(U)$, the image $\gamma W_i$ is also a connected component of $\pi^{-1}(U)$. It follows that $\gamma W_i=W_i$, so $\gamma\in P_i$, and the two points represent the same point of $W_i/P_i$. Being a bijective local biholomorphism, $p_i|_{W_i/P_i}\colon W_i/P_i\to E_i$ is a biholomorphism. Its inverse gives an open holomorphic embedding
\[
  j_i\colon E_i\hookrightarrow N_i
  \qquad\text{with}\qquad
  p_i\circ j_i=\mathrm{id}_{E_i}.
\]
As each $N_i$ is Stein, we can choose a smooth, nonnegative strictly plurisubharmonic exhaustion function $h_i\colon N_i\to[0,\infty)$.

\medskip
\noindent\textbf{Step 3: Gluing on the transition region.}
Pick intermediate constants $\epsilon_1<\epsilon_1'<\epsilon_2'<\epsilon_2$. The sets $\{\inj_M\le\epsilon_1'\}$ and $\{\inj_M\ge\epsilon_2'\}$ are disjoint closed subsets of $M$. Choose a smooth cutoff function $\chi\colon M\to[0,1]$ such that $\chi\equiv 1$ on $\{\inj_M\le\epsilon_1'\}$ (which is a neighborhood of $\{\inj_M\le\epsilon_1\}$) and $\chi\equiv 0$ on $\{\inj_M\ge\epsilon_2'\}$. In particular,
\[
  \supp\chi\subset\{\inj_M\le\epsilon_2'\}
  \subset\{\inj_M<\epsilon_2\}\subset U.
\]
We define a function $\Psi\colon M\to[0,\infty)$ by
\begin{equation}\label{eq:Psi-def}
  \Psi(x)=
  \begin{cases}
   \chi(x)\big(h_i(j_i(x))+i\big), & x\in E_i,\\
   0, & x\in M\setminus U .
  \end{cases}
\end{equation}
Note that adding the index $i$ gives $\Psi(x)\ge i$ on $E_i\setminus K$, which will guarantee that each sublevel set meets only finitely many thin components. We verify that $\Psi$ is smooth on $M$. The open sets $E_i$ are pairwise disjoint in $U$, so every point of $U$ has a neighborhood lying inside a single $E_i$, where $\Psi=\chi\cdot(h_i\circ j_i+i)$ is smooth. On the other hand, $\supp\chi$ is closed in $M$ and contained in $U$, so every point of $M\setminus U$ has a neighborhood disjoint from $\supp\chi$, on which $\Psi\equiv 0$. Thus $\Psi\in C^\infty(M)$, even if the boundaries $\partial E_i$ accumulate at points of $M\setminus U$.

Let
\[
  A=\big\{x\in M:\epsilon_1\le\inj_M(x)\le\epsilon_2\big\}\subset K.
\]
On $M\setminus A$, the cutoff $\chi$ is locally constant, taking the value $1$ on $\{\inj_M<\epsilon_1\}$ and $0$ on $\{\inj_M>\epsilon_2\}$. Hence $\Psi$ agrees locally on $M\setminus A$ either with $h_i\circ j_i+i$ or with $0$, and we have $i\partial\bar{\partial}\Psi\ge 0$ on $M\setminus A$.

To handle the possible negativity of $i\partial\bar{\partial}\Psi$ on $A$, we decompose $A$ using the level sets of $\rho$:
\[
  A_m=A\cap\big\{x\in M:m\le\rho(x)\le m+1\big\}
  \qquad(m=0,1,2,\dots).
\]
By properness of $\rho$ on $K=K_{\epsilon_1}$, each closed subset $A_m\subset K$ is compact. Let $\omega$ denote the K\"ahler form of the complex hyperbolic metric on $M$. Whenever $A_m\ne\varnothing$, compactness of $A_m$ and strict plurisubharmonicity of $\rho$ give constants $c_m>0$ and $b_m\ge 0$ such that
\[
  i\partial\bar{\partial}\rho\ge c_m\omega,
  \qquad
  i\partial\bar{\partial}\Psi\ge-b_m\omega
  \qquad\text{on }A_m.
\]
If $A_m=\varnothing$, we set $c_m=1$ and $b_m=0$. Now let
\[
  q_m=2+\max_{0\le k\le m}\frac{b_k}{c_k}\qquad(m\ge0).
\]
We choose a smooth nondecreasing function $q\colon\R\to[2,\infty)$ that interpolates from $q_m$ to $q_{m+1}$ on each interval $[m,m+1]$, is constant near each integer, and satisfies $q(t)=q_0$ for $t\le 0$. Put
\[
  \lambda(t)=\int_0^t q(s)\,ds .
\]
Then $\lambda$ is smooth and convex on $\R$, with $\lambda(t)\ge 2t\ge t$ for $t\ge 0$, $\lambda''(t)=q'(t)\ge 0$, and $\lambda'(t)=q(t)\ge q_m>b_m/c_m$ on $[m,m+1]$. We define $\Phi\colon M\to[0,\infty)$ by
\begin{equation}\label{eq:Phi-def}
  \Phi(x)=\lambda(\rho(x))+\Psi(x)\qquad(x\in M).
\end{equation}
On each $A_m$, we compute
\[
  i\partial\bar{\partial}\Phi
  =\lambda''(\rho)\,i\partial\rho\wedge\bar{\partial}\rho
   +\lambda'(\rho)\,i\partial\bar{\partial}\rho
   +i\partial\bar{\partial}\Psi
  \ge \bigl(\lambda'(\rho)c_m-b_m\bigr)\omega>0.
\]
On $M\setminus A$, we have $i\partial\bar{\partial}\rho>0$, $\lambda'(\rho)\ge 2$, and $i\partial\bar{\partial}\Psi\ge 0$, so $i\partial\bar{\partial}\Phi>0$ everywhere on $M$.

\medskip
\noindent\textbf{Step 4: Exhaustion property of $\Phi$.}
Fix $T\ge 0$. From $\Psi\ge 0$ and $\lambda(t)\ge t$ for $t\ge 0$, any $x\in K$ with $\Phi(x)\le T$ satisfies $\rho(x)\le\lambda(\rho(x))\le T$. We have
\[
  K\cap\{\Phi\le T\}\subset K\cap\{\rho\le T\},
\]
and the right-hand side is compact by properness of $\rho$ on $K$. If instead $x\in M\setminus K=\{\inj_M<\epsilon_1\}$, then $x\in E_i$ for some $i\in I$ and $\chi(x)=1$. The bound $\Phi(x)\le T$ implies
\[
  h_i(j_i(x))+i=\Psi(x)\le\Phi(x)\le T,
\]
which gives $i\le\lfloor T\rfloor$ and $h_i(j_i(x))\le T$. Applying $p_i$ with $p_i(j_i(x))=x$ shows that $x\in p_i\bigl(\{z\in N_i:h_i(z)\le T\}\bigr)$. Putting the two cases together,
\begin{equation}\label{eq:sublevel-inclusion}
  \{x\in M:\Phi(x)\le T\}\ \subset\
  \bigl(K\cap\{\rho\le T\}\bigr)\ \cup\
  \bigcup_{i\in I,\, i\le \lfloor T\rfloor} p_i\bigl(\{z\in N_i:h_i(z)\le T\}\bigr).
\end{equation}
For each $i$, $h_i$ is an exhaustion on $N_i$ and $p_i\colon N_i\to M$ is continuous; every image $p_i(\{h_i\le T\})$ is compact in $M$, even if points of $j_i(E_i)$ approach $\partial(j_i(E_i))$ inside $N_i$. The closed sublevel set $\{\Phi\le T\}$ lies in a finite union of compact sets and is compact. By Grauert's theorem, $\Phi$ is a smooth strictly plurisubharmonic exhaustion function on $M$, and $M$ is Stein.
\end{proof}

\section{Hyperconvexity, Examples, and Geometric Applications}\label{applications}

\subsection{Hyperconvexity and Bergman completeness}
For a relatively compact open set $V\subset M$, the \emph{relative extremal function} \cite[\S1]{ES} is $h_V(x)=\sup\{v(x):v\in\PSH(M),\ v\le 0,\ v|_V\le -1\}$. By the Poletsky--Rosay theorem \cite{Rosay}, $h_V(x)=-\sup_{f(0)=x}\sigma(f^{-1}(V)\cap\T)$, so $-b_{\overline{V}}\le h_V\le 0$. Under \eqref{moment}, Proposition~\ref{vanishing} thus shows that $h_V(x)\to 0$ uniformly as $r(x)\to\infty$ in any thick part $K_\epsilon$, regardless of thin ends.

\begin{corollary}\label{cor:hyperconvex}
Suppose $\Gamma\subset\mathrm{PU}(n,1)$ is discrete, torsion-free, and satisfies \eqref{moment} (in particular, $\delta(\Gamma)<2$). If $\inf_{x\in M}\inj_M(x)>0$, then $M=\B^n/\Gamma$ admits a smooth bounded negative strictly plurisubharmonic exhaustion tending to $0$ at infinity, so $M$ is hyperconvex and Bergman complete.
\end{corollary}

\begin{proof}
Let $\epsilon_0=\inf_{x\in M}\inj_M(x)>0$. Then $M=K_{\epsilon_0}$, and Proposition~\ref{vanishing} gives $b_C(x)\to 0$ as $r(x)\to\infty$ for every compact subset $C\subset M$. Choose a continuous function $\phi\colon M\to[0,1]$ that vanishes on a nonempty relatively compact open set $V_0$ and equals $1$ outside some compact set $C\subset M$. By Lemma~\ref{continuity}, $u_\phi$ is continuous and plurisubharmonic on $M$, with $0\le u_\phi\le\phi\le 1$ and $u_\phi\ge 1-b_C$. Since $u_\phi=0$ on $V_0$, the maximum principle gives $u_\phi<1$ on $M$. Hence $u:=u_\phi-1$ is continuous and plurisubharmonic, satisfies $-1\le u<0$, and tends to $0$ as $r(x)\to\infty$.

Next, let $v<0$ be Chen's orbital potential \eqref{eq:chen-v} and set $w=e^v-1$; then $-1<w<0$ is smooth and strictly plurisubharmonic on $M$. On $\{s<0,\ t<0\}$, the function $F(s,t)=-\sqrt{(-s)(-t)}$ is smooth, negative, and convex (its Hessian has positive diagonal entries and determinant $0$), with $\partial_s F>0$ and $\partial_t F=\frac12\sqrt{(-s)/(-t)}>0$. On any relatively compact open set $U\Subset M$, $(u,w)(U)$ stays in a compact subset of $\{s<0,\ t<0\}$, and $\partial_t F(u,w)\ge c>0$ on $U$ for some constant $c$. On $U$, $F(s,t)-ct$ is convex and nondecreasing in both variables; $F(u,w)-cw$ is plurisubharmonic on $U$, and $F(u,w)$ is continuous and strictly plurisubharmonic on $M$. From $|F(u,w)|\le\sqrt{-u}$,
\[
  \lim_{r(x)\to\infty}F(u(x),w(x))=0.
\]
One-sided Richberg approximation \cite[Satz~4.2]{Richberg} gives a smooth strictly plurisubharmonic function $\psi$ on $M$ with $F(u,w)<\psi<F(u,w)+\frac12|F(u,w)|$. Then $\psi\colon M\to(-1,0)$ is a smooth negative strictly plurisubharmonic exhaustion tending to $0$ at infinity, and Chen's theorem \cite[Theorem~1]{Chen04} implies completeness of the intrinsic Bergman metric.
\end{proof}

\begin{remark}
Chen \cite[Corollary~1]{Chen08} already established the \emph{existence} of the intrinsic Bergman metric on $M$ under unweighted convergence of the Poincar\'e series at $s=2$. Corollary~\ref{cor:hyperconvex} proves its \emph{completeness} when $\inf_{x\in M}\inj_M(x)>0$, by means of \cite[Theorem~1]{Chen04}.

Vanishing boundary return is also necessary for hyperconvexity. If $\psi<0$ is a plurisubharmonic exhaustion on $M$ with $\psi\to 0$ at infinity, then for any nonempty compact $C\subset M$ and any analytic disc $f$ centered at $x$,
\[
  \psi(x)\le\int_\T\psi(f(\zeta))\,d\sigma(\zeta)
  \le (\max_C\psi)\,\sigma\bigl(f^{-1}(C)\cap\T\bigr),
\]
and hence
\[
  b_C(x)\le\frac{\psi(x)}{\max_C\psi}\longrightarrow 0.
\]
Moreover, $\delta(\Gamma)<2$ alone does not imply hyperconvexity: the punctured disc $\D^*=\B^1/\Z$ has $\delta(\Z)=1<2$, but every bounded negative subharmonic function on $\D^*$ extends across $0$, so no negative exhaustion tending to $0$ exists.
\end{remark}

\subsection{Endpoint examples at \texorpdfstring{$\delta(\Gamma)=2$}{delta(Gamma)=2} and abelian covers of complex geodesics}

\begin{example}\label{ex:endpoint}
Let $\Lambda\subset\mathrm{SU}(1,1)$ be a torsion-free uniform lattice such that $\Sigma=\D/\Lambda$ is a compact Riemann surface of genus $g\ge 2$. We embed $\Lambda$ block-diagonally in $\mathrm{PU}(n,1)$ so that it leaves invariant a complex geodesic $D\simeq\B^1\subset\B^n$ and acts trivially on the orthogonal complement. Let $\Gamma=[\Lambda,\Lambda]$ be the commutator subgroup, so that $\Lambda/\Gamma\simeq\Z^{2g}$, and fix a basepoint $o\in D$. By the orbital counting theorem of Pollicott and Sharp \cite{PS}, in the curvature $-1$ metric on $D$ the number of $\Gamma$-orbit points in a ball of radius $T$ is asymptotic to $c\,e^T/T^g$. Passing to our curvature $-4$ metric divides all distances by $2$; hence the counting function $N(R)=\#\{\gamma\in\Gamma:\ell_\gamma<R\}$ satisfies
\begin{equation}\label{eq:PS-count}
  N(R)\sim c'\frac{e^{2R}}{R^g}\qquad(R\to\infty).
\end{equation}
In particular, $\delta(\Gamma)=2$ for every $g\ge 2$. For $k\ge 1$, let $S_k=\{\gamma\in\Gamma:k\le\ell_\gamma<k+1\}$. Then $\#S_k=N(k+1)-N(k)\sim c'(e^2-1)e^{2k}k^{-g}$, and we obtain
\[
  \sum_{\gamma\in S_k}e^{-2\ell_\gamma}\asymp k^{-g},
  \qquad
  \sum_{\gamma\in S_k}(1+\ell_\gamma)e^{-2\ell_\gamma}\asymp k^{1-g}.
\]
When $g\ge 3$, the series \eqref{moment} converges and Theorem~\ref{main} applies in every dimension $n\ge 1$. Moreover, the nearest-point projection $q_D\colon X\to D$ is $\Lambda$-equivariant and $1$-Lipschitz; for every $y\in X$ and $\gamma\in\Gamma\setminus\{1\}$,
\[
  d_X(y,\gamma y)\ge d_D\bigl(q_D(y),\gamma q_D(y)\bigr)\ge\operatorname{sys}(\Sigma)>0,
\]
where $\operatorname{sys}(\Sigma)$ is the systole of $\Sigma$ in the curvature $-4$ metric. It follows that $\inf_{x\in M}\inj_M(x)\ge\frac12\operatorname{sys}(\Sigma)>0$, and Corollary~\ref{cor:hyperconvex} applies as well. For $g=2$, $\sum_{\gamma\in\Gamma}e^{-2\ell_\gamma}<\infty$ while \eqref{moment} diverges.
\end{example}

\begin{lemma}\label{subball}
Let $G\subset\mathrm{PU}(n,1)$ be a discrete, torsion-free subgroup preserving a totally geodesic complex hyperbolic subspace $D\simeq\B^k\subset\B^n$ with $1\le k\le n$, and let $S=D/G$ and $N=\B^n/G$. Then:
\begin{enumerate}
 \item $N$ is Stein if and only if $S$ is Stein.
 \item $N$ admits a smooth bounded negative strictly plurisubharmonic exhaustion tending to $0$ at infinity if and only if $S$ does.
\end{enumerate}
\end{lemma}

\begin{proof}
The case $k=n$ is trivial, so we assume $1\le k<n$. Choose ball coordinates $(z,w)\in\C^k\times\C^{n-k}$ such that $D=\{w=0\}$. Every element of $\mathrm{PU}(n,1)$ that preserves $D$ has the block form
\[
  (z,w)\longmapsto
  \left(\frac{Az+b}{cz+d},\frac{Uw}{cz+d}\right),
  \qquad U\in\mathrm{U}(n-k).
\]
Thus the projection $p(z,w)=z$ descends to a holomorphic retraction $p\colon N\to S$ onto the closed complex submanifold $S\subset N$. Likewise, the function $t(z,w)=|w|^2/(1-|z|^2)$ is $G$-invariant and descends to a smooth function $t\colon N\to[0,1)$. On the open set $\{w\ne 0\}$, we have $\log t=\log|w|^2-\log(1-|z|^2)$, which is plurisubharmonic. Hence $t=e^{\log t}$ is plurisubharmonic on $\{w\ne 0\}$, and by continuity on all of $N$. Along each fiber $z=\text{const}$, we have $i\partial\bar{\partial}t=(1-|z|^2)^{-1}\sum_{j=1}^{n-k}i\,dw_j\wedge d\bar{w}_j>0$.

We first verify that for every compact set $E\subset S$ and every $b\in(0,1)$, the set $\{x\in N:p(x)\in E,\ t(x)\le b\}$ is compact. Indeed, if $z$ lies in a closed ball $\{|z|\le r_0\}$ of $\B^k$ ($0<r_0<1$) and $t(z,w)\le b$, then
\[
  |z|^2+|w|^2\le |z|^2+b(1-|z|^2)=b+(1-b)|z|^2\le b+(1-b)r_0^2<1.
\]
We may cover $E$ by finitely many compact sets admitting lifts into $\B^k$; the bound above shows that the preimage of $\{p\in E,\ t\le b\}$ over each lift is compact in $\B^n$, and therefore $\{p\in E,\ t\le b\}$ is compact in $N$.

Suppose now that $S$ is Stein, and let $u\colon S\to[0,\infty)$ be a smooth strictly plurisubharmonic exhaustion function. Put $\Phi=u\circ p-\log(1-t)$ on $N$. Then $\Phi$ is smooth, and
\[
  i\partial\bar{\partial}\Phi
  =p^*(i\partial\bar{\partial}u)+\frac{i\partial\bar{\partial}t}{1-t}+\frac{i\partial t\wedge\bar{\partial}t}{(1-t)^2}>0
\]
everywhere on $N$, because $p^*(i\partial\bar{\partial}u)$ is positive on vectors transverse to the fibers while $i\partial\bar{\partial}t$ is positive along the fibers. For every $T\ge 0$, the sublevel set $\{\Phi\le T\}$ is contained in $\{u\circ p\le T,\ t\le 1-e^{-T}\}$, which is compact. Hence $N$ is Stein.

Next, suppose that $S$ admits a smooth strictly plurisubharmonic exhaustion $-1\le v<0$ tending to $0$ at infinity. Define $F(s,\tau)=-\sqrt{(-s)(-\tau)}$ on $\{s<0,\ \tau<0\}$, and set
\[
  \Psi(x)=F\bigl(v(p(x)),\,t(x)-1\bigr)=-\sqrt{\bigl(-v(p(x))\bigr)\bigl(1-t(x)\bigr)}.
\]
As $F$ is smooth and convex on $\{s<0,\ \tau<0\}$ with $\partial_s F>0$ and $\partial_\tau F>0$, we obtain
\[
  i\partial\bar{\partial}\Psi
  \ge (\partial_s F)\,p^*(i\partial\bar{\partial}v)+(\partial_\tau F)\,i\partial\bar{\partial}t>0
\]
on $N$. Given $\eta\in(0,1)$, the inequalities $-1\le v<0$ and $0\le t<1$ show that
\[
  \{\Psi\le-\eta\}\subset\{x\in N:p(x)\in\{-v\ge\eta^2\},\ t(x)\le 1-\eta^2\}.
\]
As $\{-v\ge\eta^2\}$ is compact in $S$, the set $\{\Psi\le-\eta\}$ is compact in $N$. Thus $\Psi$ is a smooth bounded negative strictly plurisubharmonic exhaustion on $N$ tending to $0$ at infinity.

For the converse in both (1) and (2), note that $S$ is a closed complex submanifold of $N$, so any exhaustion function on $N$ of either type restricts to an exhaustion function of the same type on $S$.
\end{proof}

\begin{theorem}\label{abelian}
Let $\Lambda\subset\mathrm{SU}(1,1)$ be a torsion-free uniform lattice of genus $g\ge2$, embedded block-diagonally in $\mathrm{PU}(n,1)$ with invariant complex geodesic $D\simeq\B^1\subset\B^n$. For any epimorphism $\phi\colon\Lambda\to\Z^d$ ($1\le d\le2g$), let $H=\ker(\phi)$. Then:
\begin{enumerate}
 \item The quotient $N=\B^n/H$ is Stein for every $1\le d\le2g$.
 \item $N=\B^n/H$ is hyperconvex if and only if $d\ge3$. When $d\ge3$, $N$ admits a smooth bounded negative strictly plurisubharmonic exhaustion tending to zero at infinity, and its intrinsic Bergman metric is complete.
 \item For every $1\le d\le2g$, the Carath\'eodory pseudodistance of $N$ vanishes identically on $S=D/H$.
\end{enumerate}
\end{theorem}

\begin{proof}
The curve $S=D/H$ is a connected, noncompact Riemann surface, and is therefore Stein by Behnke--Stein. Lemma~\ref{subball}(1) then gives that $N=\B^n/H$ is Stein for all $1\le d\le2g$.

Suppose that $d\le2$. The $\Z^d$-cover $S=D/H$ of the compact Riemann surface $\Sigma=D/\Lambda$ is recurrent for Brownian motion \cite[Theorem~4]{LS}, so every bounded-above subharmonic function on $S$ is constant. A negative plurisubharmonic exhaustion function on $N$ tending to zero at infinity would restrict to a bounded, nonconstant negative subharmonic exhaustion on the closed noncompact surface $S$, which is impossible. Hence $N$ is not hyperconvex when $d\le2$.

Now suppose that $d\ge3$. Let $p_t(o,x)$, $t>0$, be the heat kernel on the Riemannian surface $S$, satisfying $\partial_t p_t=\Delta_S p_t$.
The deck group $\Lambda/H\simeq\Z^d$ has polynomial growth of degree $d$, so Dungey's Gaussian heat-kernel estimate on covering manifolds \cite[(1) and \S2]{Dungey} gives constants $C,c>0$ such that
\[
  p_t(o,x)\le C t^{-d/2}\exp\!\left(-\frac{c\,d_S(o,x)^2}{t}\right)
  \qquad\forall t\ge1,\ \forall x\in S.
\]
For $d\ge3$, the integral
\[
  v(x)=-\int_1^\infty p_t(o,x)\,dt
\]
converges to a bounded negative function on $S$, and dominated convergence gives
\[
  \lim_{d_S(o,x)\to\infty}v(x)=0.
\]
Integrating the heat equation against a test function shows that $\Delta_S v=p_1(o,\cdot)>0$ in the sense of distributions. By elliptic regularity, $v$ is a smooth, negative, strictly subharmonic exhaustion on $S$. Lemma~\ref{subball}(2) and Chen's theorem \cite[Theorem~1]{Chen04} then prove that $N$ is hyperconvex and Bergman complete.

Finally, by the Lyons--Sullivan theorem \cite[Theorem~1]{LS}, every bounded harmonic function on a regular abelian cover $S$ of a compact Riemannian manifold $\Sigma$ is constant. Hence any holomorphic map $f\colon N\to\D$ is constant on $S$, and therefore the Carath\'eodory pseudodistance of $N$ vanishes between any two points of $S$.
\end{proof}

\begin{remark}\label{rem:d345}
By \cite{PS}, the subgroup $H=\ker(\Lambda\to\Z^d)$ in Theorem~\ref{abelian} satisfies $N_H(R)\sim c\,e^{2R}R^{-d/2}$ under curvature $-4$, so $\delta(H)=2$ for every $1\le d\le 2g$. Summing over unit shells, $\sum_{\gamma\in H}e^{-2\ell_\gamma}<\infty$ if and only if $d\ge 3$, whereas \eqref{moment} converges if and only if $d\ge 5$. For $d=3$ and $d=4$ (including the genus-$2$ commutator cover), $N$ is still hyperconvex and Bergman complete with $\delta(H)=2$, even though \eqref{moment} diverges.
\end{remark}

\subsection{Classifying spaces and holomorphic realization of periods}

\begin{corollary}\label{cor:topology-periods}
Let $\Gamma\subset\mathrm{PU}(n,1)$ be discrete and torsion-free, satisfying \eqref{moment}, and let $H\subset\Gamma$ be any subgroup.
\begin{enumerate}
 \item $H$ admits a classifying space $K(H,1)$ of real CW dimension at most $n$. In particular, $H^k(H;V)=0$ for every $\Z H$-module $V$ and all $k>n$.
 \item For every period homomorphism $\alpha\colon H\to(\C,+)$, there exists a holomorphic function $G\colon\B^n\to\C$ with nowhere-vanishing differential $dG\ne0$, such that
 \[
  G(\gamma z)-G(z)=\alpha(\gamma)
  \qquad\forall z\in\B^n,\ \forall\gamma\in H.
 \]
 In particular, if $\alpha(H)\subset\Z$, including the case of the zero homomorphism, then $\exp(2\pi iG)$ descends to a holomorphic submersion $M_H\to\C^*$ inducing $\alpha$ on fundamental groups.
\end{enumerate}
\end{corollary}

\begin{proof}
Any subgroup $H\subset\Gamma$ inherits \eqref{moment}, and $M_H=X/H$ is a Stein $K(H,1)$ of complex dimension $n$ by Theorem~\ref{main}. The Andreotti--Frankel theorem \cite{AF} gives (1). For (2), since $M_H$ is Stein, Majcen's theorem \cite[Theorem~1]{Majcen} shows that the de Rham cohomology class of $\alpha$ in $H^1(M_H;\C)\simeq\mathrm{Hom}(H,\C)$ can be represented by a closed holomorphic $1$-form $\theta$ on $M_H$ without zeros. Pulling $\theta$ back to the simply connected ball $\B^n$ and integrating, we obtain a holomorphic primitive $G\colon\B^n\to\C$ with $dG=\pi_H^*\theta\ne0$, and
\[
  G(\gamma z)-G(z)=\int_z^{\gamma z}\pi_H^*\theta=\alpha(\gamma).
\]
This proves the corollary.
\end{proof}

\subsection{Branched covers of compact ball quotients}
Our results also produce Stein, Bergman-complete covers of non-locally-symmetric projective varieties, constructed as branched covers of compact ball quotients by Stover and Toledo \cite{ST}.

\begin{theorem}\label{thm:branched}
Let $Y=X/\Lambda$ be a compact smooth complex hyperbolic manifold, and let $f\colon Z\to Y$ be a finite surjective holomorphic map from a connected compact complex manifold $Z$. Let $H\subset\Lambda$ be a subgroup such that $Y_H=X/H$ admits a smooth bounded negative strictly plurisubharmonic exhaustion tending to zero at infinity; this holds in particular if $H$ satisfies \eqref{moment} or the hypotheses of Theorem~\ref{real-thm}. Then every connected component $W$ of the fiber product $Z\times_Y Y_H$ is an unramified covering space of $Z$, and is Stein, hyperconvex and Bergman complete.
\end{theorem}

\begin{proof}
Fix basepoints $z_0\in Z$ and $y_0=f(z_0)\in Y$, and let $(z_0,gH)$, with $g\in\Lambda$, be a sheet above $z_0$ lying in the connected component $W\subset Z\times_Y Y_H$. By base change, the projection $W\to Z$ is an unramified covering map corresponding, in the left-action convention, to the subgroup $f_*^{-1}(gHg^{-1})\subset\pi_1(Z,z_0)$; thus the distinguished sheet $(z_0,1H)$ corresponds to $f_*^{-1}(H)$. The induced holomorphic map $\widetilde{f}\colon W\to Y_H$ is proper and finite. Because $W$ is connected and $\dim W=\dim Y_H$, the image $\widetilde{f}(W)$ is a closed analytic subvariety of full dimension in $Y_H$, so $\widetilde{f}$ is surjective.

When $H\subset\Lambda$ satisfies \eqref{moment},
\[
  \inf_{Y_H}\inj_{Y_H}\ge\inf_Y\inj_Y>0,
\]
and Corollary~\ref{cor:hyperconvex} gives a smooth bounded negative strictly plurisubharmonic exhaustion on $Y_H$. By \cite[Theorem~3.1(i)]{NL} (pulling back the exhaustion along $\widetilde{f}$ and perturbing near the ramification locus), $W$ admits a continuous bounded negative strictly plurisubharmonic exhaustion $\varphi<0$ tending to $0$ at infinity. One-sided Richberg approximation \cite{Richberg} produces a smooth strictly plurisubharmonic exhaustion $\psi$ with
\[
  \varphi<\psi<\varphi+\frac12|\varphi|,
\]
so $W$ is Stein and hyperconvex. Bergman completeness follows from \cite[Theorem~1]{Chen04}.
\end{proof}

\begin{example}
In every complex dimension $n\ge2$, Stover and Toledo \cite[Theorem~1.5 and Proposition~5.1]{ST} construct smooth projective varieties $Z$ admitting finite cyclic branched coverings
\[
  f\colon Z\to Y=X/\Lambda
\]
such that $Z$ is not homotopy equivalent to any locally symmetric manifold. Theorem~\ref{thm:branched} then produces Stein, Bergman-complete unramified covers $W\to Z$, both for cyclic hyperbolic subgroups $H=\langle\gamma\rangle\subset\Lambda$, where $\delta(H)=0$, and at the critical exponent $\delta(H)=2$. For $n=2$, a component of the branch divisor in $Y$ is a totally geodesic compact Riemann surface. Taking $H=[L,L]$, where $L$ is a finite-index subgroup of its surface group of genus $g\ge3$, gives an infinitely generated subgroup $H\subset\Lambda$ with $\delta(H)=2$ satisfying \eqref{moment}.
\end{example}

\section{Quotients Preserving a Real Hyperbolic Subspace and Symmetric Domains}\label{symm-section}

\subsection{Smoothed distance and proof of Theorem~\ref{real-thm}}
To prove Theorem~\ref{real-thm}, we combine a $\Gamma$-invariant K\"ahler potential vanishing along $\HR^k$ with a smoothed distance function on $M$. In \cite[proof of Corollary~1.4]{Sarem}, Sarem used a smoothed distance with bounded Hessian to construct an unbounded plurisubharmonic exhaustion and to deduce Steinness. By controlling the gradients of both functions as well, we can pass to a negative exponential and obtain a bounded negative strictly plurisubharmonic exhaustion directly.

\begin{lemma}\label{smooth-distance}
Let $X_0$ be a homogeneous K\"ahler Hadamard manifold with K\"ahler form $\omega$, and let $N=X_0/G$, where $G$ is a group of holomorphic isometries acting freely and properly discontinuously on $X_0$. Suppose there exists a smooth function $P\colon N\to[0,\infty)$ such that $i\partial\bar{\partial}P\ge c\omega$ for some constant $c>0$. Then:
\begin{enumerate}
 \item $N$ is Stein.
 \item If $|dP|_N$ is bounded on $N$, then $N$ admits a smooth bounded negative strictly plurisubharmonic exhaustion tending to $0$ at infinity; in particular, $N$ is hyperconvex and Bergman complete.
\end{enumerate}
\end{lemma}

\begin{proof}
Let $\pi_0\colon X_0\to N$ be the covering map. Fix a basepoint $o_N\in N$, and let $\widetilde{r}(y)=d_N(\pi_0(y),o_N)$ be the lifted distance function on $X_0$, which is $G$-invariant and $1$-Lipschitz. Because $X_0$ is a Hadamard manifold, the squared distance $d_{X_0}(y,z)^2$ is smooth on $X_0\times X_0$. We choose a smooth radial kernel $K(y,z)=b\,\chi\bigl(d_{X_0}(y,z)^2\bigr)\ge 0$ supported in $\{d_{X_0}(y,z)<1\}$ and normalized so that
\[
  \int_{X_0}K(y,z)\,d\mathrm{vol}(z)=1.
\]
By homogeneity of $X_0$, the constant $b>0$ does not depend on $y$. Consider the convolution
\begin{equation}\label{eq:R-conv}
  R(y)=\int_{X_0}K(y,z)\,\widetilde{r}(z)\,d\mathrm{vol}(z)
  \qquad(y\in X_0).
\end{equation}
The function $R$ is smooth and $G$-invariant, and satisfies $|R(y)-\widetilde{r}(y)|\le 1$ on $X_0$. Differentiating the normalization identity in $y$ gives, for $j=1,2$,
\[
  \nabla^j R(y)=\int_{X_0}\nabla_y^j K(y,z)\,\bigl(\widetilde{r}(z)-\widetilde{r}(y)\bigr)\,d\mathrm{vol}(z).
\]
Since $|\widetilde{r}(z)-\widetilde{r}(y)|<1$ on $\supp K(y,\cdot)$ and $\int_{X_0}|\nabla_y^j K(y,z)|\,d\mathrm{vol}(z)$ is independent of $y$ by homogeneity, $R$ descends to a smooth exhaustion on $N$ with globally bounded $|dR|_N$ and $|\nabla^2 R|_N$ (hence bounded $i\partial\bar{\partial}R$). Choose $C\ge 0$ with $i\partial\bar{\partial}R\ge -C\omega$ and $A>0$ with $Ac\ge C+1$. Then $F=R+AP$ is a smooth nonnegative exhaustion on $N$ with $i\partial\bar{\partial}F\ge\omega$, which proves (1). If $|dP|_N$ is bounded on $N$, then $|dF|_N$ is bounded as well, so there exists $L>0$ such that
\[
  i\partial F\wedge\bar{\partial}F\le L\omega
\]
on $N$. Fix $a\in(0,1/L)$ and put $\psi=-e^{-aF}\in[-1,0)$. Then
\[
  i\partial\bar{\partial}\psi
  =a e^{-aF}\bigl(i\partial\bar{\partial}F-a\,i\partial F\wedge\bar{\partial}F\bigr)
  \ge a e^{-aF}(1-aL)\omega>0,
\]
and $\psi$ tends to $0$ at infinity.
\end{proof}

\begin{proof}[Proof of Theorem~\ref{real-thm}]
After conjugating $\Gamma$ by an element of $\mathrm{PU}(n,1)$, we may assume that
\[
  \HR^k=\Bigl\{(x_1,\dots,x_k,0,\dots,0)\in\R^k\times\{0\}^{n-k}:
  \sum_{j=1}^k x_j^2<1\Bigr\}.
\]
Let $Z=(Z_0,Z_1,\dots,Z_n)$ be homogeneous coordinates on $\C^{n+1}$, and consider the Hermitian form $H$ and complex quadratic form $Q_k$ given by
\[
  H(Z)=-|Z_0|^2+\sum_{j=1}^n |Z_j|^2,
  \qquad
  Q_k(Z)=-Z_0^2+\sum_{j=1}^k Z_j^2.
\]
We identify $\B^n$ with the negative cone $\{[Z]\in\mathbb{CP}^n:H(Z)<0\}$ via $z\mapsto[1:z_1:\dots:z_n]$. Note that $\C^{n+1}$ decomposes as the $H$-orthogonal direct sum $\C^{k,1}\oplus\C^{n-k}$, where $\C^{k,1}=\{Z_{k+1}=\dots=Z_n=0\}$ is the complex span of the cone over $\HR^k$ and $\C^{n-k}=\{Z_0=\dots=Z_k=0\}$. Every element $g\in\mathrm{PU}(n,1)$ preserving $\HR^k$ preserves both this orthogonal decomposition and the real slice of $\C^{k,1}$; after rescaling by a unit complex number, it lifts to a matrix in $\mathrm{O}(k,1)\times\mathrm{U}(n-k)$, unique up to sign. Such a matrix leaves $|Q_k(Z)|$ and $-H(Z)$ invariant, while scalar multiplication $Z\mapsto cZ$ ($c\in\C^*$) scales both by $|c|^2$. Setting $Z=(1,z_1,\dots,z_n)$, we obtain a smooth $\Gamma$-invariant function on $\B^n$:
\begin{equation}\label{eq:P-real}
  P(z)=\log\frac{|Q_k(Z)|}{-H(Z)}
  =\log\left|1-\sum_{j=1}^k z_j^2\right|-\log\bigl(1-|z|^2\bigr)
  \qquad(z\in\B^n).
\end{equation}
Let $q(z)=1-\sum_{j=1}^k z_j^2$. For every $z\in\B^n$, we have
\[
  |q(z)|\ge\Rea q(z)\ge 1-\sum_{j=1}^k|z_j|^2\ge 1-|z|^2>0.
\]
Hence $P\ge 0$ on $\B^n$, with $P=0$ on $\HR^k$, and $q$ maps $\B^n$ holomorphically into the right half-plane $\Pi=\{w\in\C:\Rea w>0\}$. In particular, $\log|q|$ is pluriharmonic on $\B^n$, so
\[
  i\partial\bar{\partial}P
  =-i\partial\bar{\partial}\log\bigl(1-|z|^2\bigr)
  =c_0\omega
\]
for a positive constant $c_0$ (with $c_0=2$ under the convention $\omega(v,w)=g_X(Jv,w)$).

We now bound the gradient of $P$. On $\Pi$, the Poincar\'e metric of constant curvature $-4$ has line element $|dw|/(2\Rea w)$. Applying the Schwarz--Pick lemma to $q\colon\B^n\to\Pi$, we get
\[
  \frac{|dq(v)|}{2\Rea q(z)}\le |v|_X
  \qquad\text{for all }v\in T_z\B^n.
\]
Using $|q(z)|\ge\Rea q(z)$, we deduce that
\[
  \big|d(\log|q|)(v)\big|
  \le\frac{|dq(v)|}{|q(z)|}
  \le\frac{|dq(v)|}{\Rea q(z)}
  \le 2|v|_X.
\]
For the second summand of $P$, we use $1-|z|^2=\operatorname{sech}^2 d_X(0,z)$, so that
\[
  -\log(1-|z|^2)=2\log\cosh d_X(0,z),
\]
whose gradient has norm bounded by $2\tanh d_X(0,z)\le 2$. Therefore $|dP|_X\le 4$ on $X$. Applying Lemma~\ref{smooth-distance}(2) and Chen's theorem \cite[Theorem~1]{Chen04} completes the proof of Theorem~\ref{real-thm}.
\end{proof}

\begin{remark}
For $k=n$, Theorem~\ref{real-thm} answers the question of Chen \cite[Problem~(Q3)]{Chen13} for all discrete torsion-free subgroups of $\mathrm{PO}(n,1)$. Steinness alone also passes, by the Stein covering theorem, to subgroups of the geometrically finite or parabolic groups already covered by Sarem's real-subspace theorem \cite{Sarem,SaremThesis}. In contrast, Theorem~\ref{real-thm} applies to arbitrary discrete torsion-free stabilizers of $\HR^k$, and provides a bounded negative strict exhaustion. In the context of Grauert tubes of real symmetric spaces, Burns, Halverscheid and Hind \cite[proof of Corollary~11]{BHH} established Steinness of the crown quotient when the group acts cocompactly on the real symmetric space. In our setting, the potential $P$ vanishes identically along $\HR^k$, so the smoothed distance $R$ of Lemma~\ref{smooth-distance} is essential to guarantee properness along sequences escaping inside $\HR^k/\Gamma$.
\end{remark}

\subsection{A Bergman diastasis criterion on bounded symmetric domains}
When $k=n$, the function $P$ in \eqref{eq:P-real} equals $\frac{1}{2(n+1)}$ times the Bergman diastasis of $\B^n$ evaluated at $(z,\bar z)$. The same construction works on any bounded symmetric domain; see Adachi \cite{Adachi18} for bidisc quotients, and Seo \cite[(3.3), Lemma~3.2]{Seo} and Takakura \cite[Lemma~2.4]{Takakura} for holomorphic fiber bundles.

\begin{proposition}\label{symmetric-domain}
Let $\Omega\subset\C^N$ be a bounded symmetric domain with Bergman kernel $K_\Omega(z,w)$ and Bergman K\"ahler form $\omega_B=i\partial\bar{\partial}\log K_\Omega(z,z)$, and let $G\subset\Aut(\Omega)$ be a discrete, torsion-free subgroup. Suppose there exists an antiholomorphic map $s\colon\Omega\to\Omega$ such that $s(gz)=g\,s(z)$ for all $g\in G$ and $z\in\Omega$. Then $\Omega/G$ admits a smooth bounded negative strictly plurisubharmonic exhaustion tending to $0$ at infinity; in particular, $\Omega/G$ is Stein, hyperconvex, and Bergman complete.
\end{proposition}

\begin{proof}
We realize $\Omega$ in its Harish-Chandra bounded circular realization centered at $0$. By circular invariance, $K_\Omega(z,0)=K_\Omega(0,0)>0$ for all $z\in\Omega$. Using the transformation law of the Bergman kernel and the transitivity of $\Aut(\Omega)$, we see that $K_\Omega(z,w)$ never vanishes on $\Omega\times\Omega$. We may therefore consider the two-point Bergman diastasis
\[
  D(z,w)=\log\frac{K_\Omega(z,z)\,K_\Omega(w,w)}{|K_\Omega(z,w)|^2},
\]
which is smooth and invariant under the diagonal action of $\Aut(\Omega)$. By the Cauchy--Schwarz inequality in $A^2(\Omega)$, we have $D(z,w)\ge 0$ on $\Omega\times\Omega$. As $s$ commutes with $G$, the function
\begin{equation}\label{eq:Ps-diastasis}
  P_s(z)=D(z,s(z))
  =\log\frac{K_\Omega(z,z)\,K_\Omega(s(z),s(z))}{|K_\Omega(z,s(z))|^2}
  \qquad(z\in\Omega)
\end{equation}
is smooth, nonnegative, and $G$-invariant. Note that $z\mapsto K_\Omega(z,s(z))$ is holomorphic and nowhere vanishing on $\Omega$, so $\log|K_\Omega(z,s(z))|^2$ is pluriharmonic. Moreover, for any $v\in T^{1,0}_z\Omega$, writing $ds(v)=\bar w$ with $w\in T^{1,0}_{s(z)}\Omega$, we have
\[
  i\partial\bar{\partial}\bigl(\log K_\Omega(s(z),s(z))\bigr)(v,\bar v)
  =\omega_B(w,\bar w)\ge 0.
\]
It follows that $-s^*\omega_B\ge 0$, and hence $i\partial\bar{\partial}P_s=\omega_B-s^*\omega_B\ge\omega_B$.

We next show that $|dP_s|_{\omega_B}$ is bounded on $\Omega$. By $\Aut(\Omega)$-invariance of $D$, to bound $|d_1D(z,w)|_{\omega_B}$ we may assume that $z=0$. At the origin, we have $K_\Omega(0,w)=K_\Omega(0,0)>0$ and $d\log K_\Omega(z,z)|_{z=0}=0$. Moreover, scalar rotations satisfy
\[
  K_\Omega(e^{i\theta}z,e^{i\theta}w)=K_\Omega(z,w),
\]
which implies that in the power series expansion of $K_\Omega(z,w)$ at $(0,0)$, the coefficient of each linear term $z_j$ is linear in $\bar w$. Boundedness of the Harish-Chandra realization in $\C^N$ then implies that $|d_1D(0,w)|_{\omega_B}$ is uniformly bounded for $w\in\Omega$, and symmetry $D(z,w)=D(w,z)$ gives the same bound for $|d_2D(z,w)|_{\omega_B}$. Viewing $s$ as a holomorphic map $\Omega\to\overline{\Omega}$, it contracts the Kobayashi metric. By $\Aut(\Omega)$-invariance, the Kobayashi and Bergman metrics on $\Omega$ are uniformly equivalent, so $|ds|_{\omega_B}$ and hence $|dP_s|_{\omega_B}$ are bounded on $\Omega$. Since $(\Omega,\omega_B)$ is a homogeneous K\"ahler Hadamard manifold, Lemma~\ref{smooth-distance}(2) and \cite[Theorem~1]{Chen04} complete the proof.
\end{proof}

\begin{remark}
In fact, Proposition~\ref{symmetric-domain} implies Theorem~\ref{real-thm} for all $1\le k\le n$, as $s$ need not be an automorphism. With $\HR^k$ placed in standard position as in the proof of Theorem~\ref{real-thm} and $z=(z',z'')\in\B^n$ ($z'\in\C^k$, $z''\in\C^{n-k}$), the antiholomorphic self-map $s(z',z'')=(\bar z',0)$ satisfies $|s(z)|=|z'|\le|z|<1$. In homogeneous coordinates $Z=(W,Z'')\in\C^{k,1}\oplus\C^{n-k}$ it reads $s([W:Z''])=[\overline{W}:0]$ (with $H(W,0)\le H(W,Z'')<0$), so for every $g\in\Gamma$ represented by $(A,U)\in\mathrm{O}(k,1)\times\mathrm{U}(n-k)$ we have
\[
  s\bigl(g[W:Z'']\bigr)=[\overline{AW}:0]=[A\overline{W}:0]=g\,s\bigl([W:Z'']\bigr).
\]
Thus Proposition~\ref{symmetric-domain} applies directly to $(\B^n,\Gamma,s)$; we kept the direct proof of Theorem~\ref{real-thm} above because it is elementary and avoids the Harish-Chandra realization and Kobayashi--Bergman comparison.
\end{remark}

\begin{remark}
For higher-rank locally symmetric quotients without antiholomorphic symmetries, holomorphic convexity and Steinness have been studied via Patterson--Sullivan theory and entropy bounds in \cite{SaremThesis} (including joint work of Sarem with C.~Davalo).
\end{remark}

\begin{example}
\begin{enumerate}
 \item On the Siegel upper half-space $\mathcal{H}_m=\{Z\in\mathrm{Sym}_m(\C):\operatorname{Im}Z>0\}$, the antiholomorphic involution $s(Z)=-\overline{Z}$ commutes with every congruence $Z\mapsto AZA^{\mathsf{t}}$ ($A\in\mathrm{GL}(m,\R)$), so Proposition~\ref{symmetric-domain} applies to $\mathcal{H}_m/G$ for every discrete torsion-free group $G$ of such transformations. Via the normalized action
 \[
   [A]\cdot Z=|\det A|^{-2/m}AZA^{\mathsf{t}},
 \]
 $\mathrm{PGL}(m,\R)$ embeds into these congruences. Proposition~\ref{symmetric-domain} therefore applies to every discrete torsion-free subgroup $G\subset\mathrm{PGL}(m,\R)$, such as the images of principal congruence subgroups of $\mathrm{SL}(m,\Z)$ of level at least $3$.

 \item Let $\Omega$ be a bounded symmetric domain and let $G\subset\Aut(\Omega)$ be a discrete, torsion-free subgroup acting diagonally on $\Omega\times\overline{\Omega}$. The antiholomorphic flip $s(z,\bar w)=(w,\bar z)$ commutes with $G$, so $(\Omega\times\overline{\Omega})/G$ is Stein, hyperconvex, and Bergman complete. This extends \cite[Example~3.16(1)]{Takakura} to arbitrary discrete torsion-free subgroups $G$.

 When $\Omega=\D$ and $\Lambda\subset\Aut(\D)$ is a torsion-free uniform lattice, the quotient $(\D\times\overline{\D})/\Lambda$ is the maximal Grauert tube of $\D/\Lambda$, whose hyperconvexity was proved by Adachi \cite[Proposition~2.4]{Adachi18} (see also \cite{Adachi}). Under $(z,\bar w)\mapsto(z,w)$, Adachi's exhaustion
 \[
   -\sqrt{\delta(z,w)},
   \qquad
   \delta(z,w)=\frac{(1-|z|^2)(1-|w|^2)}{|1-zw|^2},
 \]
 corresponds to \eqref{eq:Ps-diastasis}: $P_s=-4\log\delta$ on $\D\times\overline{\D}$, so $-e^{-aP_s}=-\delta^{4a}$, giving $-\sqrt{\delta}$ for $a=1/8$. When $\D/\Lambda$ is compact, $P_s$ is already proper; in general, adding the smoothed distance $R$ extends this construction to arbitrary $\Omega$, non-cocompact $G$, and general equivariant $s$.

 This bidisc example also shows that the complex structure, rather than metric growth alone, is decisive. With each factor $\D$ of curvature $-4$, the holomorphic diagonal action on $\D\times\D$ embeds the compact curve $\D/\Lambda$ into $(\D\times\D)/\Lambda$ and obstructs Steinness. In contrast, $(\D\times\overline{\D})/\Lambda$ is hyperconvex, even though both actions have the same Riemannian product displacement $\sqrt{2}\,d_\D(o,\gamma o)$ and the same critical exponent $\delta(\Lambda)=\sqrt{2}<2$.
\end{enumerate}
\end{example}
\section*{Acknowledgments}
I am deeply grateful to my advisor, Chenglong Yu, for introducing this problem, for many stimulating discussions, and for helping me organize and clarify the ideas of this paper.

\medskip
\noindent\textbf{Use of AI tools.}
The development of the arguments in this research benefited greatly from AI tools. I acknowledge using GPT6 Astra to help organize proofs and implement ideas. I structured the paper and arranged the proof strategy according to my own understanding, and I take full responsibility for the mathematical content. While writing and polishing the manuscript, I also used Gemini 4 (Neon, Hydrogen, Helium) and MiniMax M4 to assist with organizing the language and looking up references.


\begin{thebibliography}{DPPS11}
\raggedright



\bibitem[Ada18]{Adachi18}
M. Adachi, \emph{On a hyperconvex manifold without non-constant bounded holomorphic functions}, in \emph{Geometric Complex Analysis}, Springer Proc. Math. Stat. \textbf{246}, Springer, Singapore (2018), 1--10.
[arXiv:1804.09569].

\bibitem[Ada22]{Adachi}
M. Adachi, \emph{On weighted Bergman spaces of a domain with Levi-flat boundary II}, Complex Anal. Synerg. \textbf{8} (2022), article 9.
[doi:10.1007/s40627-022-00097-0].

\bibitem[AF59]{AF}
A. Andreotti and T. Frankel, \emph{The Lefschetz theorem on hyperplane sections},
Ann. of Math. (2) \textbf{69} (1959), 713--717.
[doi:10.2307/1970034].

\bibitem[BGS85]{BGS85}
W. Ballmann, M. Gromov and V. Schroeder, \emph{Manifolds of Nonpositive Curvature}, Progress in Mathematics \textbf{61}, Birkh\"auser, Boston, 1985.
[doi:10.1007/978-1-4684-9159-3].

\bibitem[BHH03]{BHH}
D. Burns, S. Halverscheid and R. Hind, \emph{The geometry of Grauert tubes and complexification of symmetric spaces}, Duke Math. J. \textbf{118} (2003), 465--491.
[arXiv:math/0109186].

\bibitem[Chen04]{Chen04}
B.-Y. Chen, \emph{Bergman completeness of hyperconvex manifolds},
Nagoya Math. J. \textbf{175} (2004), 165--170.
[doi:10.1017/S0027763000008941].

\bibitem[Chen08]{Chen08}
B.-Y. Chen, \emph{Properly discontinuous actions on bounded domains}, preprint (2008).
[arXiv:0804.0493].

\bibitem[Chen13]{Chen13}
B.-Y. Chen, \emph{Discrete groups and holomorphic functions}, Math. Ann. \textbf{355} (2013), 1025--1047.
[doi:10.1007/s00208-012-0810-4].

\bibitem[CMW26]{CMW}
C. Connell, D. B. McReynolds and S. Wang, \emph{The natural flow and the critical exponent}, preprint (2026).
[arXiv:2302.12665v4].

\bibitem[CI99]{CI}
K. Corlette and A. Iozzi, \emph{Limit sets of discrete groups of isometries of exotic hyperbolic spaces},
Trans. Amer. Math. Soc. \textbf{351} (1999), 1507--1530.
[doi:10.1090/S0002-9947-99-02113-3].

\bibitem[DPPS11]{DPPS}
F. Dal'Bo, M. Peign\'e, J.-C. Picaud and A. Sambusetti,
\emph{On the growth of quotients of Kleinian groups}, Ergodic Theory Dynam. Systems \textbf{31} (2011), 835--851.
[doi:10.1017/S0143385710000131].

\bibitem[DK20]{DK}
S. Dey and M. Kapovich, \emph{A note on complex-hyperbolic Kleinian groups}, Arnold Math. J. \textbf{6} (2020), 397--406.
[arXiv:2001.04012].

\bibitem[DDF12]{DDF}
B. Drinovec Drnov\v{s}ek and F. Forstneri\v{c}, \emph{The Poletsky--Rosay theorem on singular complex spaces},
Indiana Univ. Math. J. \textbf{61} (2012), 1407--1423.
[doi:10.1512/iumj.2012.61.4686].

\bibitem[Dun04]{Dungey}
N. Dungey, \emph{Some gradient estimates on covering manifolds}, Bull. Polish Acad. Sci. Math. \textbf{52} (2004), 437--443.
[doi:10.4064/ba52-4-10].

\bibitem[ES06]{ES}
A. Edigarian and R. Sigurdsson, \emph{The relative extremal function for Borel sets in complex manifolds}, preprint (2006).
[arXiv:math/0607313].

\bibitem[Kap22]{Kapovich}
M. Kapovich, \emph{A survey of complex hyperbolic Kleinian groups}, in \emph{In the Tradition of Thurston II}, Springer (2022), 7--51.
[doi:10.1007/978-3-030-97560-9\_2].

\bibitem[LS98]{LS98}
F. L\'arusson and R. Sigurdsson, \emph{Plurisubharmonic functions and analytic discs on manifolds}, J. Reine Angew. Math. \textbf{501} (1998), 1--39.
[doi:10.1515/crll.1998.078].

\bibitem[LS03]{LS03}
F. L\'arusson and R. Sigurdsson, \emph{Plurisubharmonicity of envelopes of disc functionals on manifolds}, J. Reine Angew. Math. \textbf{555} (2003), 27--38.
[doi:10.1515/crll.2003.013].

\bibitem[LS84]{LS}
T. Lyons and D. Sullivan, \emph{Function theory, random paths and covering spaces}, J. Differential Geom. \textbf{19} (1984), 299--323.
[doi:10.4310/jdg/1214438681].

\bibitem[Maj07]{Majcen}
I. Majcen, \emph{Closed holomorphic $1$-forms without zeros on Stein manifolds},
Math. Z. \textbf{257} (2007), 925--937.
[doi:10.1007/s00209-007-0153-0].

\bibitem[NL87]{NL}
Nguyen Van Khue and Le Van Thanh, \emph{On the invariance of $q$-convexity and hyperconvexity under finite holomorphic surjections}, Trans. Amer. Math. Soc. \textbf{302} (1987), 47--54.
[doi:10.1090/S0002-9947-1987-0887495-2].

\bibitem[PP26]{PP}
J. Parkkonen and F. Paulin, \emph{Equidistribution of common perpendiculars in negative curvature},
J. Mod. Dyn. \textbf{22} (2026), 287--308.
[doi:10.3934/jmd.2026006].

\bibitem[Pol91]{Pol91}
E. A. Poletsky, \emph{Plurisubharmonic functions as solutions of variational problems}, Proc. Sympos. Pure Math. \textbf{52}, Part 1 (1991), 163--171.
[doi:10.1090/pspum/052.1/1128523].

\bibitem[Pol93]{Pol93}
E. A. Poletsky, \emph{Holomorphic currents}, Indiana Univ. Math. J. \textbf{42} (1993), 85--144.
[doi:10.1512/iumj.1993.42.42006].

\bibitem[PS94]{PS}
M. Pollicott and R. Sharp, \emph{Orbit counting for some discrete groups acting on simply connected manifolds with negative curvature},
Invent. Math. \textbf{117} (1994), 275--302.
[doi:10.1007/BF01232242].

\bibitem[Ric68]{Richberg}
R. Richberg, \emph{Stetige streng pseudokonvexe Funktionen}, Math. Ann. \textbf{175} (1968), 257--286.
[doi:10.1007/BF02063212].

\bibitem[Ros03]{Rosay}
J.-P. Rosay, \emph{Poletsky theory of disks on holomorphic manifolds}, Indiana Univ. Math. J. \textbf{52} (2003), 157--170.
[doi:10.1512/iumj.2003.52.2170].

\bibitem[Sar25]{SaremThesis}
W. Sarem, \emph{Stein quotients via Patterson--Sullivan theory and the Shafarevich conjecture}, PhD thesis, Universit\'e Grenoble Alpes, 2025.

\bibitem[Sar26]{Sarem}
W. Sarem, \emph{Holomorphic functions on geometrically finite quotients of the ball}, J. \'Ec. polytech. Math. \textbf{13} (2026), 321--348.
[doi:10.5802/jep.328].

\bibitem[Seo22]{Seo}
A. Seo, \emph{Weakly $1$-completeness of holomorphic fiber bundles over compact K\"ahler manifolds}, J. Lond. Math. Soc. (2) \textbf{106} (2022), 2305--2341.
[doi:10.1112/jlms.12635].

\bibitem[ST22]{ST}
M. Stover and D. Toledo, \emph{Residual finiteness for central extensions of lattices in $\mathrm{PU}(n,1)$ and negatively curved projective varieties}, Pure Appl. Math. Q. \textbf{18} (2022), 1771--1797.
[arXiv:2108.12404].

\bibitem[Tak26]{Takakura}
M. Takakura, \emph{Stein criteria for holomorphic fibre bundles}, preprint (2026).
[arXiv:2611.01693].

\end{thebibliography}
\end{document}